\documentclass[11pt,a4paper]{article}
\usepackage{amsfonts}
\usepackage{amssymb}
\usepackage{amsmath}
\usepackage{amsthm}
\usepackage{indentfirst}
\usepackage{enumerate}
\usepackage[numbers,sort&compress]{natbib}
\allowdisplaybreaks

\newtheorem{theorem}{Theorem}[section]
\newtheorem{corollary}[theorem]{Corollary}

\newtheorem{lemma}[theorem]{Lemma}

\newtheorem{problem}[theorem]{Problem}

\begin{document}
\setlength{\emergencystretch}{5em}
\title
{\LARGE \textbf{Unimodality and log-concavity of the coefficients of hook immanantal polynomials for linear combination matrices of graphs
\thanks{Supported by NSFC (No. 12261071) and NSF of Qinghai Province (No. 2025-ZJ-902T).} }}

\author{Xiangshuai Dong$^a$, Tingzeng Wu$^{b,c}$\thanks{{Corresponding author.\newline
\emph{E-mail addresses}: mathtzwu@163.com, a3566293588@163.com
}} \\
{\small $^{a}$ School of Mathematical Sciences, Xiamen University,  }\\
{\small  Xiamen, 361005,  P.R.~China} \\
{\small $^{b}$ School of Mathematics and Statistics, Qinghai Minzu University, }\\
{\small  Xining, Qinghai 810007, P.R.~China} \\
{\small $^{c}$ Qinghai Institute of Applied Mathematics, Xining, Qinghai 810007, P.R.~China}}
\date{}

\maketitle
\noindent {\bf Abstract:} For each partition $\lambda$ of $n$, let $\chi_\lambda$ be the irreducible character of the symmetric group $\mathcal{S}_n$ corresponding to $\lambda$. For any $n\times n$ matrix $M=[m_{ij}]$, the immanant of $M$ corresponding to the character $\chi_\lambda$ is defined by
\[
\operatorname{Imm}_\lambda(M)=\sum_{\sigma\in \mathcal{S}_n}\chi_\lambda(\sigma)
\prod_{i=1}^n m_{i,\sigma(i)}.
\]
Let $I_n$ be the $n\times n$ identity matrix. For each hook partition $\lambda=(k,1^{n-k})$, $\operatorname{Imm}_{(k,1^{n-k})}(xI_n-M)$ is called the hook immanantal polynomial of the matrix $M$. For any graph $G$, let $D(G)$ and $A(G)$ be the degree matrix and adjacency matrix of $G$, respectively. For real numbers $\beta$ and $\gamma$, $H(G)=\beta D(G)+\gamma A(G)$ is called the linear combination matrix of the graph $G$. In this paper, we prove that when $\beta>0$ and $|\gamma|\leq\beta$, the sequence of absolute values of the coefficients of each hook immanantal polynomial of $H(G)$ is unimodal and log-concave, and its positive terms form a strictly log-concave sequence.

%\smallskip

\section{Introduction}\label{sec1}
For each partition $\lambda$ of $n$, let $\chi_\lambda$ be the irreducible character of the symmetric group $\mathcal{S}_n$ corresponding to $\lambda$. For any $n \times n$ matrix $M = [m_{ij}]$, the {\em immanant} of $M$ associated with $\chi_\lambda$ is the generalized matrix function defined by
\[
 \operatorname{Imm}_\lambda(M)=\sum_{\sigma\in\mathcal{S}_n}\chi_\lambda(\sigma)
                  \prod_{i=1}^n m_{i,\sigma(i)}.
\]
Let $I_n$ be the $n\times n$ identity matrix. We call $\operatorname{Imm}_\lambda(xI_n-M)$ the {\em immanantal polynomial} of $M$ corresponding to the partition $\lambda$. When $\lambda=(k,1^{n-k})$ $(1\leq k\leq n)$, $\operatorname{Imm}_\lambda(\cdot)$ is called a {\em hook immanant}, and $\operatorname{Imm}_\lambda(xI_n-M)$ is called the {\em hook immanantal polynomial} of $M$. In particular, $\operatorname{Imm}_\lambda(M)$ is the determinant $\operatorname{det} M$ when $k=1$ and the permanent $\operatorname{per} M$ when $k=n$. Computing hook immanants is very challenging. B\"{u}rgisser \cite{bur} proved that computing hook immanants of matrices is VNP-complete. For studies on immanants of matrices, see \cite{don2,wu1}.

Let $G$ be any simple graph with $n$ vertices. The degree and adjacency matrices of $G$ are denoted by $D(G)$ and $A(G)$, respectively. In \cite{don1,don2}, we introduced the concept of linear combination matrices. The {\em linear combination matrix} of $G$ is defined as $H(G)=\beta D(G)+\gamma A(G)$, where $\beta$ and $\gamma$ are real numbers. When $(\beta,\gamma)$ takes the values $(0,1)$, $(1,-1)$, and $(1,1)$, $H(G)$ is, respectively, the adjacency matrix $A(G)$, the Laplacian matrix $L(G)$, and the signless Laplacian matrix $Q(G)$ of the graph $G$. When $(\beta,\gamma)=(\alpha,1-\alpha)$ and $0\leq\alpha\leq1$, $H(G)$ is the $A_\alpha$ matrix of the graph $G$, namely $A_\alpha(G)=\alpha D(G)+(1-\alpha)A(G)$. Let $1\leq k\leq n$. For the hook partition $(k,1^{n-k})$, write
\begin{equation}\label{eq1}
 \operatorname{Imm}_{(k,1^{n-k})}(xI_n-H(G))=\sum_{r=0}^n(-1)^r c_{(k,1^{n-k}),r}(H(G))x^{n-r}.
\end{equation}
Fix $k$ and $H(G)$; we abbreviate $c_{(k,1^{n-k}),r}(H(G))$ as $c_{k,r}(H(G))$ or $c_r$. In \eqref{eq1}, the coefficient of $x^{n-r}$ is $(-1)^r c_r$, whose absolute value is $|c_r|$. Obviously, $\operatorname{Imm}_{(k,1^{n-k})}(I_n+tH(G))=\sum_{r=0}^n c_rt^r$.

Let $a_0,a_1,\ldots,a_n$ be a sequence of nonnegative real numbers. If there exists an integer $m$ $(0\leq m\leq n)$ such that
\[
 a_0\leq a_1\leq\cdots\leq a_m\geq\cdots\geq a_n,
\]
then the sequence is called {\em unimodal}. If for any $1\leq r\leq n-1$, $a_r^2\geq a_{r-1}a_{r+1}$, then the sequence is called {\em log-concave}. If $a_i a_\ell>0$ and $i<r<\ell$ imply $a_r>0$, then the sequence is said to have {\em no internal zeros}. It is well known that log-concave sequences with no internal zeros are unimodal.

Unimodality and log-concavity of polynomial coefficients are among the classical problems in combinatorics. Boros and Moll \cite{bm} proved that for polynomials whose coefficients are nonnegative and nondecreasing when listed in ascending order of degree, adding $1$ to the variable yields polynomials with unimodal coefficient sequences. Alvarez et al. \cite{alv} generalized this conclusion to the case where the variable is increased by any positive integer, and conjectured that the added number can be any positive real number. Wang and Yeh \cite{wypf} gave a unified proof that the row generating polynomials of unsigned Stirling numbers of the first kind, Stirling numbers of the second kind, and Eulerian numbers all have only real zeros, so their coefficient sequences are all unimodal and log-concave. Llamas and Mart\'{\i}nez-Bernal \cite{lm} further proved that, under the coefficient conditions of Boros and Moll, increasing the variable by any real number greater than or equal to $1$ yields polynomials with strictly log-concave coefficient sequences. Br\"and\'en and Huh \cite{bh} proved that dividing the coefficients of bivariate Lorentzian polynomials by the corresponding binomial coefficients yields log-concave sequences with no internal zeros.

Read \cite{read} conjectured that for all graphs, the absolute values of the coefficients of their chromatic polynomials form unimodal sequences. Hoggar \cite{hog} further conjectured that these sequences are strictly log-concave when restricted to their positive terms. Lieb \cite{lieb68} proved that for complete graphs, the sequences of absolute values of the coefficients of the chromatic polynomials consist precisely of unsigned Stirling numbers of the first kind and are strictly log-concave when restricted to their positive terms. Huh \cite{huh} proved that for all graphs, the absolute values of the coefficients of their chromatic polynomials form log-concave sequences, thereby solving Read's conjecture. Subsequently, Huh \cite{huh2} proved Hoggar's conjecture. According to \mbox{Adiprasito et al. \cite{ahk}}, Rota and Heron generalized Read's unimodality conjecture to the sequences of absolute values of the coefficients of matroid characteristic polynomials, and Welsh further proposed the corresponding log-concavity conjecture. \mbox{Adiprasito et al. \cite{ahk}} proved this conjecture. Heilmann and Lieb \cite{hl} proved that the matching generating polynomials of graphs have only real zeros, so the coefficient sequences of these polynomials are unimodal and log-concave \cite{sl}. Wang and Zhu \cite{wz} proved that for trees obtained from paths by attaching the same number of leaves to each path vertex, the coefficient sequences of the independence polynomials are log-concave and hence unimodal. Bendjeddou and Hardiman \cite{bend} proved that the independence polynomials of all graphs in the class they obtained by edge replacement have unimodal and log-concave coefficient sequences. Kiani and Mirzakhah \cite{km} proved that for all graphs, the absolute values of the coefficients of the characteristic polynomials of their (signless) Laplacian matrices form unimodal and log-concave sequences. The characteristic polynomials of (signless) Laplacian matrices of graphs are special cases of the hook immanantal polynomials of linear combination matrices. Therefore, a natural question is:
\begin{problem}\label{prob1}
Let $G$ be any graph with $n\geq2$ vertices. Is the sequence of absolute values of the coefficients of the immanantal polynomial of the linear combination matrix $\beta D(G)+\gamma A(G)$ of $G$ unimodal or log-concave?
\end{problem}

In this paper, we study Problem \ref{prob1} and obtain the following result.

\begin{theorem}\label{thm1}
Let $G$ be any graph with $n\geq2$ vertices. If $\beta>0$ and $|\gamma|\leq\beta$, then the sequence of absolute values of the coefficients of each hook immanantal polynomial of the linear combination matrix $H(G)=\beta D(G)+\gamma A(G)$ is unimodal and log-concave. In particular, all positive terms of this sequence form a strictly log-concave sequence.
\end{theorem}

By applying Theorem \ref{thm1} to the three choices $(\beta,\gamma)=(1,-1)$, $(1,1)$, and $(\alpha,1-\alpha)$, where $1/2\leq\alpha\leq1$, we obtain the following corollary.

\begin{corollary}\label{cor1}
Let $G$ be any graph with $n\geq2$ vertices. Then the sequences of absolute values of the coefficients of the hook immanantal polynomials of $L(G)$, $Q(G)$, and $A_\alpha(G)$ $(1/2\leq\alpha\leq1)$ are unimodal and log-concave.
\end{corollary}

The paper is organized as follows. In Section \ref{sec2}, we introduce some basic concepts and lemmas. In Section \ref{sec3}, we prove Theorem \ref{thm1}. Section \ref{sec6} gives a brief summary.

\section{Preliminaries}\label{sec2}

In this section, we first introduce some basic concepts and notation, and then give the lemmas needed to prove Theorem \ref{thm1}.

Let $G$ be any graph with $n$ vertices, where $n\geq2$. Denote vertex $v_i$ by $i$, and write $V=V(G)=\{1,2,\ldots,n\}$, $d_i=d(v_i)$. For $S\subseteq V$ and $i,j\in V$, we write $Si=S\cup\{i\}$, $Sij=S\cup\{i,j\}$, and $S-i=S\setminus\{i\}$. Let $\mathcal{S}_n$ denote the symmetric group on $V$, and let $\mathrm{id}$ denote the identity permutation. For $\sigma\in\mathcal{S}_n$, let $P_\sigma$ be the corresponding permutation matrix, whose $i$th row has a $1$ in column $\sigma(i)$ and zeros elsewhere. When $\sigma(U)=U$, let $\sigma|_U$ denote the restriction of $\sigma$ to $U$, and let $\operatorname{sgn}(\sigma|_U)$ denote its sign. Write $\mathcal{S}_S=\{\sigma\in\mathcal{S}_n:\sigma(i)=i,\ i\in V\setminus S\}$.
Fix an integer $k$ $(1\leq k\leq n)$, and let $\lambda=(k,1^{n-k})$, $f^\lambda=\chi_\lambda(\mathrm{id})$. Here $1^{n-k}$ denotes $n-k$ copies of $1$. For any $n\times n$ matrix $B=[b_{ij}]$ and $S\subseteq V$, let
\[
 p_S^{(\lambda)}(B)=\frac{1}{f^\lambda}\sum_{\sigma\in\mathcal{S}_S}
          \chi_\lambda(\sigma)\prod_{i\in S}b_{i,\sigma(i)}.
\]
Here we use the restriction of the character $\chi_\lambda$ of $\mathcal{S}_n$ to the subgroup $\mathcal{S}_S$. When $\lambda$ is fixed, we abbreviate $p_S^{(\lambda)}(B)$ as $p_S(B)$. Let $B[U]$ denote the principal submatrix of $B$ on $U$, and let $\operatorname{det} B[U]$ denote the corresponding principal minor. We adopt the convention that $p_\varnothing(B)=1$, and that the empty product and the determinant and permanent of the empty matrix are all taken to be $1$.
For $0\leq h\leq n-1$, write $A_h=\operatorname{Imm}_{(n-h,1^h)}(H(G))$, and set $A_{-1}=A_n=0$. For integers $b$ and $c$, let
\[
 X_{b,c}=\sum_{\substack{U,W\subseteq V,\ U\cap W=\varnothing\\ |U|=b,\ |W|=c}}
          \operatorname{det} H(G)[U]\operatorname{per} H(G)[W].
\]
When $b<0$, $c<0$, or $b+c>n$, we adopt the convention $X_{b,c}=0$.
If all eigenvalues of a Hermitian matrix $B$ are nonnegative (or all positive), then $B$ is called positive semidefinite (or positive definite). If $B-C$ is positive semidefinite, we write $B\succeq C$ or $C\preceq B$. For a block matrix $B=\left[\begin{smallmatrix}B_{11}&B_{12}\\ B_{21}&B_{22}\end{smallmatrix}\right]$, if $B_{11}$ is invertible, then $B_{22}-B_{21}B_{11}^{-1}B_{12}$ is called the Schur complement of $B$ with respect to $B_{11}$.
The set $\{i:a_i\ne0\}$ is called the support of the sequence $(a_i)$. A positive sequence $a_0,a_1,\ldots,a_m$ is called strictly log-concave if $a_i^2>a_{i-1}a_{i+1}$ $(1\leq i\leq m-1)$. The convolution of two finite sequences $\mathbf{a}=(a_i)$ and $\mathbf{b}=(b_i)$ is denoted by $\mathbf{a}*\mathbf{b}$, where $(\mathbf{a}*\mathbf{b})_r=\sum_i a_i b_{r-i}$, and terms with indices out of range are taken to be zero. For integer-valued random variables $X,Y$, if $\mathbb P(X>\ell)\leq\mathbb P(Y>\ell)$ for every integer $\ell$, then $X$ is said to be less than or equal to $Y$ in the usual stochastic order.
Write $\mathbf{x}=(x_i)_{i\in V}$, $x^S=\prod_{i\in S}x_i$, and define $\mathbf{z}$ and $z^S$ similarly. Let $[z^h]F$ denote the coefficient of $z^h$ in $F$. We adopt the convention that binomial coefficients and polynomial coefficients are zero for indices outside their respective ranges. If all coefficients of $U-W$ are nonnegative, we write $U\succeq_{\rm c}W$.
Let $F$ be a real homogeneous polynomial of degree $d$ with nonnegative coefficients. The support of $F$ is the set of exponent vectors of its nonzero terms. If for any two vectors $\alpha,\delta$ in the support and any $i$ satisfying $\alpha_i>\delta_i$, there exists $\ell$ such that $\alpha_\ell<\delta_\ell$ and both $\alpha-\mathbf{e}_i+\mathbf{e}_\ell$ and $\delta-\mathbf{e}_\ell+\mathbf{e}_i$ belong to the support, then the support is said to satisfy the exchange property. Here $\mathbf{e}_i$ is the $i$-th unit coordinate vector. Let $|\alpha|$ denote the sum of the coordinates of a nonnegative integer vector $\alpha$.
Let $\partial_{x_i}$ denote partial differentiation with respect to $x_i$. For $d\geq2$, if the support of $F$ satisfies the exchange property and every partial derivative $Q$ of $F$ of order $d-2$ has a Hessian matrix $[\partial_{x_i}\partial_{x_j}Q]_{i,j}$ with at most one positive eigenvalue, then $F$ is called a Lorentzian polynomial. We adopt the convention that the zero polynomial and nonnegative-coefficient homogeneous polynomials of degree at most $1$ are Lorentzian polynomials. Polynomials with real coefficients are called real stable if they do not vanish whenever the imaginary parts of all variables are positive.
Let $b$ be an integer satisfying $1\leq b\leq n$. Assign a weight $\omega_S>0$ to each vertex set $S\subseteq V$ with $|S|\leq b$. When $|S|\leq b-2$, let $B_\omega(S)$ be the matrix whose row and column index sets are both $V\setminus S$, with entries
\[
 B_\omega(S)_{ii}=1,\qquad B_\omega(S)_{ij}=1-\frac{\omega_S\omega_{Sij}}{\omega_{Si}\omega_{Sj}}\quad(i\ne j).
\]
Assume $\beta>0$ and $|\gamma|\leq\beta$. Let $D=D(G)$, $A=A(G)=[a_{ij}]$, $q=\gamma/\beta$, and $a=|q|$. Let $N=[N_{ij}]$ and $P=[P_{ij}]$ be defined by
\[
 N_{ij}=\frac{a_{ij}}{\sqrt{d_i d_j}},\qquad P_{ij}=\frac{a_{ij}}{d_i}.
\]
Entries with zero denominators are taken to be zero. Let $M=I_n+qN$, and write
\begin{align*}
 F_D(x,\mathbf{z})&=\sum_{U\subseteq V}\operatorname{det} M[U]\frac{x^{n-|U|}}{(n-|U|)!}z^U,\\*
 F_P(y,\mathbf{z})&=\sum_{W\subseteq V}\operatorname{per} M[W]\frac{y^{n-|W|}}{(n-|W|)!}z^W.
\end{align*}
Let $S\subseteq V$ and $R=V\setminus S$. When $a<1$, for $i,j\in R$, consider walks of positive length starting at $i$ and ending at $j$ whose internal vertices all belong to $S$. Walks may repeat vertices and edges, and each walk may start and end at the same vertex. The weight of each walk is the product of the weights of its steps. For each step $u\to v$, consider the two weights $aP_{uv}$ and $aN_{uv}$. Let $T_{ij}(S)$ and $F_{ij}(S)$ denote the total weights of these walks under the first and second assignments, respectively. When $\operatorname{per} M[S]\ne0$, let
\[
 R_i(S)=\frac{\operatorname{per} M[Si]}{\operatorname{per} M[S]}\ (i\in R),\qquad
 D_{ij}(S)=\frac{\operatorname{per} M[Sij]}{\operatorname{per} M[S]}-R_i(S)R_j(S)\ (i,j\in R,\ i\ne j).
\]
For each non-isolated vertex $v$ of $G$, choose a neighbor $w$ and form the directed edge $v\to w$. Isolated vertices have outdegree zero. The resulting set of directed edges is called a pointing $O$ of $G$. For $T\subseteq V$, let $\mathcal C_T$ be the set of directed cycles in $O$ all of whose vertices belong to $T$, and let $|C|$ be the length of a directed cycle $C$. When two adjacent vertices point to each other, they form a directed $2$-cycle. Assume that each non-isolated vertex chooses its neighbor independently and uniformly at random, and let $\mathbb E$ denote the corresponding expectation. Expectations of random polynomials are taken coefficientwise.
For positive integers $s$ and real numbers $-1\leq\xi\leq1$, let
\[
 R_s(z;\xi)=(1+z)^s+\xi\bigl(1-(-z)^s\bigr),\qquad
 T_s(z;\xi)=\frac{R_s(z;\xi)}{1+z}.
\]
For $T\subseteq V$, let $F_T(z)$ denote the polynomial determined by
\[
 (1+z)F_T(z)=(1+z)^{n-\sum_{C\in\mathcal C_T}|C|}
          \prod_{C\in\mathcal C_T}R_{|C|}(z;q^{|C|}).
\]
When $\mathcal C_T=\varnothing$, the right-hand side is $(1+z)^n$. When $\mathcal C_T\ne\varnothing$, for every $C\in\mathcal C_T$ we have $R_{|C|}(-1;q^{|C|})=0$. Hence the right-hand side is always divisible by $1+z$.
For integers $s\geq2$, write
\[
 U_s=q^s\sum_{r=0}^{s-1}(-z)^r,\qquad
 B_s=(1+z)^{s-1}
      +\mathbf{1}_{\{s\geq3\}}(1+z)^{s-2}
                    \bigl(1+a^2+(1-a^2)z\bigr),
\]
where $\mathbf{1}_{\{s\geq3\}}$ equals $1$ when $s\geq3$ and $0$ when $s=2$.

\begin{lemma}\label{lem1}
Let $\lambda=(k,1^{n-k})$, $1\leq k\leq n$. Then
\begin{enumerate}[(i)]
\item (Yu and Qu, \cite{yq}) Let $B=[b_{ij}]$ be an $n\times n$ matrix. If
\[
 \operatorname{Imm}_\lambda(xI_n-B)=\sum_{r=0}^n(-1)^r c_{k,r}(B)x^{n-r},
\]
then for any $0\leq r\leq n$, we have
\[
 c_{k,r}(B)=f^\lambda\sum_{\substack{S\subseteq V\\|S|=r}}p_S(B).
\]
\item (Fulton and Harris, \cite{fh}) For any $\sigma\in\mathcal{S}_n$, we have
\[
 \sum_{h=0}^{n-1}\chi_{(n-h,1^h)}(\sigma)z^h
   =\frac{\operatorname{det}(I_n+zP_\sigma)}{1+z}.
\]
In particular, for any $0\leq h\leq n-1$, we have $f^{(n-h,1^h)}=\binom{n-1}h$.
\end{enumerate}
\end{lemma}

\begin{lemma} (Horn and Johnson, \cite{hj})\label{lem2}
The following determinant identities hold.
\begin{enumerate}[(i)]
\item Let $T$ be a finite set, let $B,C$ be square matrices with row and column index set $T$, and let $Z=\operatorname{diag}(z_i:i\in T)$. Then
\begin{align*}
 \operatorname{det}(xI_{|T|}+ZB)&=\sum_{U\subseteq T}x^{|T|-|U|}\operatorname{det} B[U]\prod_{i\in U}z_i,\\*
 \operatorname{det}(xI_{|T|}+BC)&=\operatorname{det}(xI_{|T|}+CB).
\end{align*}
\item Let $E$ and $F$ be $r\times m$ and $m\times r$ matrices, respectively, $1\leq r\leq m$. For $I\subseteq\{1,\ldots,m\}$, let $E_I$ be the submatrix of $E$ formed by the columns indexed by $I$, and let $F_I$ be the submatrix of $F$ formed by the rows indexed by $I$, in each case in their original order. Then
\[
 \operatorname{det}(EF)=\sum_{\substack{I\subseteq\{1,\ldots,m\}\\ |I|=r}}
               \operatorname{det} E_I\operatorname{det} F_I.
\]
\end{enumerate}
\end{lemma}

\begin{samepage}
\begin{lemma}\label{lem3}
Let $B=[b_{ij}]$ be an $n\times n$ matrix, and let $\lambda=(k,1^{n-k})$ with $1\leq k\leq n$. For any vertex set $S\subseteq V$ satisfying $|S|\leq n-1$, we have
\[
 f^\lambda p_S(B)=\sum_{U\subseteq S}\binom{n-1-|S|}{n-k-|U|}
                 \operatorname{det} B[U]\operatorname{per} B[S\setminus U].
\]
In addition, let $H(G)=\beta D(G)+\gamma A(G)$ and write $\operatorname{Imm}_\lambda(xI_n-H(G))=\sum_{r=0}^n(-1)^r c_rx^{n-r}$. Then
\begin{align*}
     X_{n-k,k}&=A_{n-k}+A_{n-k-1},\qquad X_{n-k+1,k-1}=A_{n-k}+A_{n-k+1},\\
     c_n&=A_{n-k},\qquad c_{n-1}=X_{n-k,k-1},\qquad
     c_{n-2}=X_{n-k,k-2}+X_{n-k-1,k-1}.
\end{align*}
\end{lemma}
\end{samepage}
\begin{proof}
Since every $\sigma\in\mathcal{S}_S$ fixes every vertex in $V\setminus S$, we have
\[
 \operatorname{det}(I_n+uP_\sigma)=(1+u)^{n-|S|}\operatorname{det}(I_{|S|}+uP_\sigma[S]).
\]
When $\sigma(U)=U$, $\operatorname{det} P_\sigma[U]=\operatorname{sgn}(\sigma|_U)$. When $\sigma(U)\ne U$, $P_\sigma[U]$ has at least one zero row. Taking $T=S$, $B=P_\sigma[S]$, $x=1$, and $Z=uI_{|S|}$ in Lemma \ref{lem2} (i), and then using Lemma \ref{lem1} (ii), we obtain
\[
 \sum_{h=0}^{n-1}\chi_{(n-h,1^h)}(\sigma)u^h
 =(1+u)^{n-1-|S|}
     \sum_{\substack{U\subseteq S\\ \sigma(U)=U}}
             \operatorname{sgn}(\sigma|_U)\,u^{|U|}.
\]
We compare the coefficients of $u^{n-k}$, multiply both sides of the resulting identity by $\prod_{i\in S}b_{i,\sigma(i)}$, and then sum over $\sigma\in\mathcal{S}_S$. For a fixed $U\subseteq S$, the restrictions of permutations satisfying $\sigma(U)=U$ to $U$ and $S\setminus U$ can be chosen independently. Since only the former restriction contributes a sign, summing over these two restrictions separately gives $\operatorname{det} B[U]$ and $\operatorname{per} B[S\setminus U]$. Therefore, the sum of the terms corresponding to a fixed $U$ is
\[
 \bigl([u^{n-k-|U|}](1+u)^{n-1-|S|}\bigr)\operatorname{det} B[U]\operatorname{per} B[S\setminus U]
 =\binom{n-1-|S|}{n-k-|U|}\operatorname{det} B[U]\operatorname{per} B[S\setminus U].
\]
Summing over $U\subseteq S$ yields the expansion of $f^\lambda p_S(B)$.

When $S=V$, $n-1-|S|=-1$, so the above binomial coefficient expansion cannot be used directly. By Lemma \ref{lem1} (ii), for any $\sigma\in\mathcal{S}_n$, we have
\[
 \operatorname{det}(I_n+uP_\sigma)=(1+u)\sum_{h=0}^{n-1}\chi_{(n-h,1^h)}(\sigma)u^h.
\]
We multiply both sides by $\prod_{i\in V}H(G)_{i,\sigma(i)}$ and sum over $\sigma$. By Lemma \ref{lem2} (i), expanding $\operatorname{det}(I_n+uP_\sigma)$ in terms of principal minors of $P_\sigma$, and then collecting, for each $b$-element subset $U$, the terms satisfying $\sigma(U)=U$, we see that the coefficient of $u^b$ on the left-hand side is $X_{b,n-b}$. Comparing the coefficients of $u^b$ on both sides gives
\[
 X_{b,n-b}=A_b+A_{b-1},\qquad 0\leq b\leq n.
\]
In the proof of Theorem \ref{thm1}, we will use this identity to estimate $c_{n-2}c_n$ in Case 2. Taking $b=n-k$ and $b=n-k+1$ in turn gives $X_{n-k,k}=A_{n-k}+A_{n-k-1}$ and $X_{n-k+1,k-1}=A_{n-k}+A_{n-k+1}$.

By Lemma \ref{lem1} (i), we have $c_n=f^\lambda p_V(H(G))=A_{n-k}$. Substitute $B=H(G)$ into the expansion of $f^\lambda p_S(B)$. When $|S|=n-1$, only terms with $|U|=n-k$ can be nonzero. When $|S|=n-2$, only terms with $|U|=n-k$ or $|U|=n-k-1$ can be nonzero. In both cases, the nonzero binomial coefficients are $1$. Let $W=S\setminus U$. Each pair of disjoint sets $U,W$ uniquely determines $S=U\cup W$. Therefore, summing over all vertex sets $S$ with $|S|=n-1$ and $|S|=n-2$, respectively, and using Lemma \ref{lem1} (i), we obtain
\[
 c_{n-1}=X_{n-k,k-1},\qquad c_{n-2}=X_{n-k,k-2}+X_{n-k-1,k-1}.\qedhere
\]
\end{proof}

\begin{lemma} (Horn and Johnson, \cite{hj})\label{lem4}
Let $X^*$ denote the conjugate transpose of $X$. Let $B=[b_{ij}]$ be an $m\times m$ Hermitian matrix, and let $i_+(B)$ be the number of positive eigenvalues of $B$, counted with multiplicity. Then
\begin{enumerate}[(i)]
\item $B$ is positive semidefinite if and only if for every $\mathbf{x}\in\mathbb{C}^m$, $\mathbf{x}^*B\mathbf{x}\geq0$. $B$ is positive definite if and only if for every nonzero $\mathbf{x}\in\mathbb{C}^m$, $\mathbf{x}^*B\mathbf{x}>0$. Principal submatrices of positive definite matrices are positive definite, and each positive definite matrix has exactly one positive definite square root.
\item If $b_{ii}\geq\sum_{j\ne i}|b_{ij}|$ $(1\leq i\leq m)$, then $B$ is positive semidefinite.
\item If $B$ and $C=[c_{ij}]$ are both $m\times m$ positive semidefinite matrices, then their entrywise product $B\circ C=[b_{ij}c_{ij}]$ is also positive semidefinite.
\item If $B=\left[\begin{smallmatrix}E&C\\ C^*&D\end{smallmatrix}\right]$, $E$ is invertible, and $J=D-C^*E^{-1}C$, then
\[
 \operatorname{det} B=\operatorname{det} E\operatorname{det} J,\qquad i_+(B)=i_+(E)+i_+(J).
\]
In particular, if $B$ is positive definite, then $J$ is positive definite.
\end{enumerate}
\end{lemma}

\begin{lemma}\label{lem5}
Let $\mathbf{a}=(a_i)$ and $\mathbf{b}=(b_i)$ be finite nonnegative log-concave sequences with no internal zeros, where terms with indices outside the respective ranges are taken to be zero. Then
\begin{enumerate}[(i)]
\item (Hoggar, \cite{hog}) The convolution $\mathbf{a}*\mathbf{b}$ has no internal zeros and is log-concave.
\item (Chen et al., \cite{clw}) Every $2\times2$ minor of the matrix $[a_{r-i}]_{r,i\geq0}$ is nonnegative, i.e., for $0\leq r<t$ and $0\leq i<j$, we have
\[
 a_{r-i}a_{t-j}-a_{r-j}a_{t-i}\geq0.
\]
\end{enumerate}
\end{lemma}
\begin{lemma}\label{lem6}
The following statements hold.
\begin{enumerate}[(i)]
\item (Br\"and\'en and Huh, \cite{bh}) Real stable homogeneous polynomials with nonnegative coefficients are Lorentzian.
\item (Br\"and\'en and Huh, \cite{bh}) The class of Lorentzian polynomials is closed under multiplication, partial differentiation, and nonnegative linear substitutions. In particular, Lorentzian polynomials remain Lorentzian under extraction of the coefficient of any prescribed monomial in any subset of the variables.
\item (Ross et al., \cite{rss}) Let $F$ be a Lorentzian polynomial and $\alpha$ a nonnegative integer vector. Retaining only those terms of $F$ in which the exponent of each variable $x_i$ is at most $\alpha_i$ yields a Lorentzian polynomial.
\item (Br\"and\'en and Huh, \cite{bh}) If the binary homogeneous polynomial $\sum_{r=0}^d u_r x^{d-r}y^r$ is Lorentzian, then $\big(u_r/\binom dr\big)_{r=0}^d$ has no internal zeros and is log-concave.
\end{enumerate}
\end{lemma}

\begin{samepage}
We now give a necessary and sufficient condition for homogeneous polynomials constructed from weights on vertex sets to be Lorentzian.
\par\nopagebreak[4]
\begin{lemma}\label{lem7}
Let $b$ be an integer satisfying $1\leq b\leq n$, and for each vertex set $S\subseteq V$ with $|S|\leq b$ let a positive number $\omega_S$ be given. Then the homogeneous polynomial
\[
 F(y,\mathbf{x})=\sum_{|S|\leq b}\omega_S\frac{y^{b-|S|}}{(b-|S|)!}x^S
\]
is Lorentzian if and only if for every vertex set $S$ with $|S|\leq b-2$, the matrix $B_\omega(S)$ is positive semidefinite. Under this condition, for any $w_1,\ldots,w_n\geq0$, let $a_r=\sum_{|S|=r}\omega_S\prod_{i\in S}w_i$ $(0\leq r\leq b)$; then
\[
 r a_r^2\geq(r+1)a_{r-1}a_{r+1},\qquad 1\leq r\leq b-1.
\]
\end{lemma}
\end{samepage}
\begin{proof}
When $b=1$, $F$ is a homogeneous polynomial of degree $1$ with nonnegative coefficients; there is no vertex set $S$ with $|S|\leq b-2$, and there is no integer $r$ with $1\leq r\leq b-1$. Assume $b\geq2$. Since every $\omega_S$ is positive, the support of $F$ consists exactly of the nonnegative integer vectors whose coordinate sum is $b$ and in which the exponent of each $x_i$ is at most $1$. For any two vectors $\alpha,\delta$ in the support, if $\alpha_i>\delta_i$, then $|\alpha|=|\delta|=b$ implies that there exists $\ell$ such that $\alpha_\ell<\delta_\ell$. In this case both $\alpha-\mathbf{e}_i+\mathbf{e}_\ell$ and $\delta-\mathbf{e}_\ell+\mathbf{e}_i$ satisfy the above conditions, so the support satisfies the exchange property.
Therefore, $F$ is Lorentzian if and only if the Hessian of every partial derivative of $F$ of order $b-2$ has at most one positive eigenvalue.
Since $F$ has degree at most $1$ in each $x_i$, any nonzero partial derivative of order $b-2$ can be written as
\[
 \partial_y^{b-2-|S|}\Bigl(\prod_{i\in S}\partial_{x_i}\Bigr)F
 =\frac{\omega_S}{2}y^2+\sum_{i\in R}\omega_{Si}yx_i+
       \sum_{\substack{i,j\in R\\i<j}}\omega_{Sij}x_ix_j,
\]
where $|S|\leq b-2$ and $R=V\setminus S$. For each such $S$, the coefficient of $y^2$ in the corresponding partial derivative is $\omega_S/2>0$, so the partial derivative is nonzero.
Deleting the zero rows and columns from its Hessian matrix gives
\[
       H_S=\begin{bmatrix}\omega_S&\mathbf{u}^{\mathsf T}\\ \mathbf{u}&W\end{bmatrix},
   \qquad u_i=\omega_{Si},\quad W_{ii}=0,\quad W_{ij}=\omega_{Sij}\ (i\ne j).
\]
Let $D_{\mathbf{u}}=\operatorname{diag}(\mathbf{u})$. By the definition of $B_\omega(S)$, the Schur complement of $H_S$ with respect to $\omega_S$ is
\[
 J_S=W-\frac{\mathbf{u}\mathbf{u}^{\mathsf T}}{\omega_S}
     =-\frac{1}{\omega_S}D_{\mathbf{u}} B_\omega(S)D_{\mathbf{u}}.
\]
Since $\omega_S>0$, Lemma \ref{lem4} (iv) gives $i_+(H_S)=1+i_+(J_S)$. Also $D_{\mathbf{u}}$ is invertible; hence $H_S$ has at most one positive eigenvalue if and only if $J_S$ is negative semidefinite, i.e., if and only if $B_\omega(S)$ is positive semidefinite. This proves the above necessary and sufficient condition.
Assume $F$ is a Lorentzian polynomial. Set $x_i=w_i t$. By Lemma \ref{lem6} (ii) and (iv), the coefficients of the resulting binary polynomial, divided by the corresponding binomial coefficients, form a log-concave sequence. Since
\[
 \frac{a_r}{(b-r)!\binom br}=\frac{r!a_r}{b!},
\]
we have, for $1\leq r\leq b-1$, $(r!a_r)^2\geq (r-1)!(r+1)!a_{r-1}a_{r+1}$. Dividing both sides by $r!(r-1)!$ gives $ra_r^2\geq(r+1)a_{r-1}a_{r+1}$.
\end{proof}

\begin{lemma}\label{lem8}
Assume $\beta>0$ and $|\gamma|\leq\beta$. Let $H(G)=\beta D(G)+\gamma A(G)$ and $M=I_n+qN$, where $q=\gamma/\beta$ and $a=|q|$. Then both $M$ and $H(G)$ are positive semidefinite, and $H(G)=(\beta D)^{1/2}M(\beta D)^{1/2}$. For any $S\subseteq V$, we have
\[
 p_S(H(G))=p_S(M)\prod_{i\in S}\beta d_i .
\]
When $a<1$, $M$ is positive definite. If in addition $G$ has no isolated vertices, then $H(G)$ is also positive definite.
\end{lemma}
\begin{proof}
For any $\mathbf{x}\in\mathbb{C}^n$, we have
\[
 |\mathbf{x}^*A\mathbf{x}|\leq \sum_{\{i,j\}\in E(G)}2|x_i||x_j|
       \leq\sum_{i=1}^n d_i |x_i|^2=\mathbf{x}^*D\mathbf{x}.
\]
By Lemma \ref{lem4} (i), we obtain $-D\preceq A\preceq D$. Restricting these inequalities to the principal submatrices indexed by the non-isolated vertices, applying a congruence transformation with the diagonal matrix $\operatorname{diag}(d_i^{-1/2}:d_i>0)$, and noting that the rows and columns of $N$ corresponding to isolated vertices are all zero, we obtain $-I_n\preceq N\preceq I_n$. Hence $M=I_n+qN$ is positive semidefinite, and when $a<1$, $M$ is positive definite. From
\[
 H(G)=(\beta D)^{1/2}M(\beta D)^{1/2}
\]
it follows that $H(G)$ is positive semidefinite, and when $a<1$ and $G$ has no isolated vertices, $H(G)$ is positive definite. For any $\sigma\in\mathcal{S}_S$, we have
\[
 \prod_{i\in S}H(G)_{i,\sigma(i)}
 =\prod_{i\in S}\bigl(\sqrt{\beta d_i}\,M_{i,\sigma(i)}
                            \sqrt{\beta d_{\sigma(i)}}\bigr)
 =\left(\prod_{i\in S}\beta d_i\right)\prod_{i\in S}M_{i,\sigma(i)}.
\]
Multiplying both sides of the above identity by $\chi_\lambda(\sigma)/f^\lambda$ and summing over $\sigma\in\mathcal{S}_S$ gives $p_S(H(G))=p_S(M)\prod_{i\in S}\beta d_i$.
\end{proof}

\begin{lemma}\label{lem9}
Assume $a=|q|<1$. Let $S\subseteq V$ and $R=V\setminus S$. For any two vertices $i,j\in R$, we have
\[
 \sum_{\ell\in R}T_{i\ell}(S)\leq1,\quad F_{ij}(S)=F_{ji}(S),\quad
 F_{ij}(S)^2=T_{ij}(S)T_{ji}(S),\quad F_{ii}(S)=T_{ii}(S).
\]
For any $T\subseteq V$, $\operatorname{per} M[T]\geq1$. For any $i\in R$, $1\leq R_i(S)\leq1+T_{ii}(S)$. For any two distinct vertices $i,j\in R$, we have
\[
 \left|D_{ij}(S)\right|\leq F_{ij}(S)^2.
\]
\end{lemma}
\begin{proof}
Consider a random walk starting at $i$. At each non-isolated vertex, the walk terminates with probability $1-a$ and continues with probability $a$, in which case it chooses a neighbor uniformly at random as the endpoint of the next step. If the starting vertex is isolated, the walk terminates immediately. For each positive-length walk from $i$ to $\ell$ whose internal vertices all belong to $S$, the probability that the random walk follows this walk and returns to $R$ for the first time equals the product of the step weights $aP_{uv}$. The events corresponding to different first-return trajectories are pairwise disjoint. Therefore, by countable additivity of probability, the series defining $T_{i\ell}(S)$ converges to the probability that the walk first returns to $R$ at vertex $\ell$ after a positive number of steps, and $\sum_{\ell\in R}T_{i\ell}(S)\leq1$. Abbreviate $T_{ij}(S)$ and $F_{ij}(S)$ as $T_{ij}$ and $F_{ij}$, respectively. Assume $d_i d_j>0$. For any positive-length walk $i=u_0,u_1,\ldots,u_m=j$ from $i$ to $j$ whose internal vertices all belong to $S$, we have
\[
 \prod_{h=1}^m aN_{u_{h-1},u_h}
  =\sqrt{\frac{d_i}{d_j}}\prod_{h=1}^m aP_{u_{h-1},u_h}.
\]
Summing over the walks satisfying the above conditions and using the convergence of the series on the right-hand side, we see that the series on the left-hand side also converges and $F_{ij}=\sqrt{d_i/d_j}\,T_{ij}$. By the symmetry of $N$, under the weight assignment in which each step $u\to v$ has weight $aN_{uv}$, every walk and its reverse have equal weight, so $F_{ij}=F_{ji}$. Hence $F_{ij}^2=T_{ij}T_{ji}$ and $F_{ii}=T_{ii}$. When $i$ or $j$ is isolated, $F_{ij}=F_{ji}=T_{ij}=T_{ji}=0$. In particular, when $i$ is isolated, $F_{ii}=T_{ii}=0$.
Write $\pi_T=\operatorname{per} M[T]$. By Lemma \ref{lem8}, $M$ is positive definite. Since all diagonal entries of $M$ are $1$, Lieb's inequality \cite{lieb} for permanents of positive semidefinite matrices gives $\pi_{Si}\geq\pi_S\operatorname{per} M[\{i\}]=\pi_S$. Starting from $\pi_\varnothing=1$ and applying the above inequality successively, we see that $1\leq \pi_U\leq \pi_S$ for every $U\subseteq S$.
Let $\rho(\omega)$ be the product of the weights $aN_{xy}$ of the steps $x\to y$ in the walk $\omega$. For each nontrivial permutation cycle $C$, let $V(C)$ denote its vertex set and write $w(C)=\prod_{x\to y\in C}M_{xy}$. For $i\in T\subseteq V$, let $\mathcal Z_i(T)$ be the set of all nontrivial permutation cycles $C$ satisfying $i\in V(C)\subseteq T$. Cycles that differ only in their starting point are regarded as the same cycle. When the cycle length is at least $3$, the two directions are counted separately. For example, when $G=K_3$, the sum of the two terms in the expansion of $\pi_V$ corresponding to the cycles $(1,2,3)$ and $(1,3,2)$ is $2(q/2)^3$. In the summation, only cycles with $w(C)\ne0$ need be considered. Expand $\pi_{Si}$ according to the cycles containing $i$; the sum of the terms corresponding to permutations that fix $i$ is $\pi_S$. Since $|M_{xy}|=aN_{xy}$ $(x\ne y)$, we have
\[
 0\leq R_i(S)-1
 =\sum_{C\in\mathcal Z_i(Si)}w(C)\frac{\pi_{S\setminus V(C)}}{\pi_S}
 \leq\sum_{C\in\mathcal Z_i(Si)}|w(C)|
 \leq F_{ii}=T_{ii}.
\]
Starting at $i$ and following the cycle order through all its vertices back to $i$ yields a closed walk whose internal vertices all belong to $S$ and whose weight is $|w(C)|$. Different cycles correspond to different closed walks, so the last inequality holds.

We prove $|D_{ij}(S)|\leq F_{ij}(S)^2$ by induction on $|S|$. When $S=\varnothing$, $D_{ij}(\varnothing)=M_{ij}^2=F_{ij}(\varnothing)^2$. Now assume $S\ne\varnothing$.
In the expansion of $\pi_{Sij}$, the nontrivial cycles containing $i$ can be divided into two classes: those containing $j$ and those not containing $j$. In the expansions of $\pi_{Sij}/\pi_S$ and $R_i(S)R_j(S)$, the sums of the terms corresponding to permutations fixing $i$ are both $R_j(S)$, so these two parts cancel. Combining the corresponding terms for cycles not containing $j$, we obtain
\[
 D_{ij}(S)=
 \sum_{\substack{C\in\mathcal Z_i(Sij)\\ j\in V(C)}} w(C)\frac{\pi_{S\setminus V(C)}}{\pi_S}
 +\sum_{C\in\mathcal Z_i(Si)}w(C)\frac{\pi_{S\setminus V(C)}}{\pi_S}
               \bigl(R_j(S\setminus V(C))-R_j(S)\bigr).
\]
Decompose each cycle in the first sum at $i,j$ into two walks $i\to j$ and $j\to i$ with no common internal vertices. This ordered pair of walks uniquely determines the original cycle $C$, and the product of the weights of the two walks is $|w(C)|$.
For a cycle in the second sum, write $C=(i,u_1,\ldots,u_\ell)$, $S_h=S\setminus\{u_1,\ldots,u_h\}$, and $S_0=S$.
For $1\leq h\leq\ell$, from $S_{h-1}=S_h\cup\{u_h\}$ we obtain $D_{j,u_h}(S_h)=R_{u_h}(S_h)(R_j(S_{h-1})-R_j(S_h))$. Since $R_{u_h}(S_h)\geq1$ and $|S_h|<|S|$, the induction hypothesis and $F_{j,u_h}(S_h)=F_{u_h,j}(S_h)$ give
\[
 |R_j(S_{h-1})-R_j(S_h)|
 =\frac{|D_{j,u_h}(S_h)|}{R_{u_h}(S_h)}
 \leq F_{u_h,j}(S_h)F_{j,u_h}(S_h).
\]
Since $S_\ell=S\setminus V(C)$, we have
\[
 |R_j(S\setminus V(C))-R_j(S)|
 \leq\sum_{h=1}^{\ell}F_{u_h,j}(S_h)F_{j,u_h}(S_h).
\]
The weights of the above walks are all nonnegative, and the corresponding series all converge, so the product can be expanded as a sum over ordered pairs of walks. Fix $h$, and choose an arbitrary term in the product expansion of $F_{u_h,j}(S_h)F_{j,u_h}(S_h)$; denote the corresponding two walks by $P_1:u_h\to j$ and $P_2:j\to u_h$.
Prepend the directed path $i,u_1,\ldots,u_h$ to $P_1$ and append the directed path $u_h,u_{h+1},\ldots,u_\ell,i$ to $P_2$.
Denote the resulting two walks by $Q_1:i\to j$ and $Q_2:j\to i$; all their internal vertices belong to $S$. Since the internal vertices of $P_1,P_2$ all belong to $S_h$, and the vertices of the cycle $C$ are distinct, none of $u_1,\ldots,u_{h-1}$ lies on $Q_2$. Therefore, the first common internal vertex encountered when starting from $i$ along $Q_1$ is exactly $u_h$.
Also, $u_h$ appears exactly once in each of the two walks. The initial segment of the first walk ending at $u_h$ and the final segment of the second walk starting at $u_h$ uniquely determine $C$ and $h$, and the remaining parts are $P_1,P_2$, respectively.
Therefore, the map from $(C,h,P_1,P_2)$ to the ordered pair of walks $(Q_1,Q_2)$ is injective. In the concatenation process, each directed edge of $C$ is used exactly once, so
\[
 \rho(Q_1)\rho(Q_2)=|w(C)|\rho(P_1)\rho(P_2).
\]
Since $Q_1,Q_2$ have the common internal vertex $u_h$, the sets of ordered walk pairs corresponding to the two sums are disjoint. Taking absolute values, summing over the two classes of cycles, and using $\pi_{S\setminus V(C)}/\pi_S\leq1$, we obtain
\[
 |D_{ij}(S)|\leq\sum_{Q_1,Q_2}\rho(Q_1)\rho(Q_2)
       =F_{ij}(S)F_{ji}(S)=F_{ij}(S)^2,
\]
where $Q_1,Q_2$ are walks from $i$ to $j$ and from $j$ to $i$, respectively, whose internal vertices all belong to $S$. The sum ranges over all ordered pairs of walks satisfying the above conditions.
\end{proof}

\begin{samepage}
\begin{lemma}\label{lem10}
Let $\lambda=(k,1^{n-k})$, $1\leq k\leq n$. For any $T\subseteq V$, let $p_T=p_T(M)$, where $M=I_n+qN$, $|q|\leq1$. Then, with respect to the random pointing of the graph $G$, we have
\begin{equation}\label{eq2}
 [z^{n-k}]\mathbb E F_T(z)=f^\lambda p_T.
\end{equation}
If $i\notin T$, then $0\leq p_{Ti}\leq2p_T$. When $a<1$, $p_T>0$ for every $T\subseteq V$. In addition, for any positive integer $s$ and real number $-1\leq\xi\leq1$, let $R_s=R_s(z;\xi)$ and $T_s=T_s(z;\xi)$. Then both $R_s$ and $T_s$ are polynomials with nonnegative coefficients, and
\[
 (1+z)R_s'\succeq_{\rm c}\frac{s}{2}R_s,\qquad
 (1+z)T_s'\succeq_{\rm c}\left(\frac{s}{2}-1\right)T_s .
\]
\end{lemma}
\end{samepage}
\begin{proof}
In every pointing, all vertices have outdegree at most one, so distinct directed cycles are vertex-disjoint. For each vertex not lying on any cycle in $\mathcal C_T$, take the factor $R_1(z;0)=1+z$. Multiplying these factors with the factors corresponding to the cycles and then dividing by $1+z$ gives $F_T$. From
\[
 \frac{R_s(z;\xi)}{1+z}
     =\sum_{h=0}^{s-1}\left(\binom{s-1}{h}+\xi(-1)^h\right)z^h ,
\]
we see that both $T_s$ and $R_s$ have nonnegative coefficients. Hence $F_T$ is a polynomial with nonnegative coefficients; this remains true even if the parameter $q^{|C|}$ of one of the cycles is replaced by $-q^{|C|}$.
We first prove identity \eqref{eq2}.
When expanding $F_T(z)$, choose an arbitrary subset of $\mathcal C_T$ (possibly empty). For each directed cycle $C$ in this subset, take $q^{|C|}(1-(-z)^{|C|})$; for each remaining directed cycle $C$, take $(1+z)^{|C|}$.
The chosen cycles are exactly all the nontrivial cycles of a permutation $\sigma\in\mathcal{S}_T$, and all other vertices are fixed points. For each nontrivial cycle of length $s$, only the terms corresponding to the identity permutation and to the cycle itself are nonzero in the determinant expansion of the associated block. Their sum is $1+(-1)^{s-1}z^s=1-(-z)^s$. Each fixed point contributes a factor $1+z$. Therefore, apart from the factors $q^{|C|}$ corresponding to the chosen cycles, the product of the remaining factors is $\operatorname{det}(I_n+zP_\sigma)/(1+z)$. For a fixed $\sigma\in\mathcal{S}_T$, as long as all its nontrivial cycles are directed cycles in the pointing, the expansion contains exactly one term corresponding to $\sigma$, and the choices for the remaining vertices are unrestricted. The identity permutation corresponds to the empty set. Since each non-isolated vertex chooses its neighbor independently, the probability that all the chosen cycles occur simultaneously equals the product of the transition probabilities $P_{uv}$ corresponding to each directed edge on these cycles. For each directed cycle $C$, we have
\[
 \prod_{u\to v\in C}P_{uv}=\prod_{u\to v\in C}N_{uv}
       =\prod_{u\in V(C)}d_u^{-1}.
\]
On taking expectations, we find that the probability that all the chosen cycles occur, multiplied by the corresponding power of $q$, is exactly $\prod_{u\in T}M_{u,\sigma(u)}$. If some nontrivial cycle of $\sigma$ does not correspond to a directed cycle in the graph, then the weight of this permutation is zero. Therefore, by Lemma \ref{lem1} (ii),
\[
 [z^{n-k}]\mathbb E F_T(z)
 =\sum_{\sigma\in\mathcal{S}_T}\chi_\lambda(\sigma)\prod_{u\in T}M_{u,\sigma(u)}
 =f^\lambda p_T.
\]
When $a<1$, the expansion of $T_s$ shows that if we divide any one factor in the above decomposition of $(1+z)F_T(z)$ by $1+z$, every resulting factor has positive coefficients from the constant term to the leading term. Hence the coefficients of $F_T$ from degree $0$ to degree $n-1$ are all positive, so $p_T>0$.
For any $q$ with $|q|\leq1$ and any $i\notin T$, the set $\mathcal C_{Ti}\setminus\mathcal C_T$ contains at most one directed cycle passing through $i$. If such a cycle exists, then changing the sign of the parameter in the corresponding cycle factor of $F_{Ti}$ yields $2F_T-F_{Ti}$. If no such cycle exists, then $F_{Ti}=F_T$. Since both $F_{Ti}$ and $2F_T-F_{Ti}$ have nonnegative coefficients, so do their expectations. Comparing the coefficients of $z^{n-k}$ and using \eqref{eq2}, we obtain $0\leq p_{Ti}\leq2p_T$.
From $R_s'=s(1+z)^{s-1}+s\xi(-z)^{s-1}$ we obtain
\[
 \frac2s\left((1+z)R_s'-\frac{s}{2}R_s\right)
 =R_s(z;-\xi)+2\xi(1+z)(-z)^{s-1}.
\]
Dividing the right-hand side by $1+z$ gives a polynomial that can differ from $T_s(z;-\xi)$ only in the coefficient of $z^{s-1}$. That coefficient is $1+\xi(-1)^{s-1}\geq0$. Since $R_s=(1+z)T_s$, we have
\[
 (1+z)T_s'-\left(\frac{s}{2}-1\right)T_s
 =\frac{s}{2}\bigl(T_s(z;-\xi)+2\xi(-z)^{s-1}\bigr)\succeq_{\rm c}0.
\]
Multiplying both sides by $1+z$ gives $(1+z)R_s'\succeq_{\rm c}(s/2)R_s$.
\end{proof}

\begin{samepage}
\begin{lemma}\label{lem11}
Let $s,k$ be integers satisfying $2\leq s\leq n$ and $37n/60\leq k\leq n$. Assume $a=|q|\leq1$, $1/3<u<1$, and $u\geq4(n-k)/n-1$. If $W=\sum_h w_hz^h\succeq_{\rm c}0$ and $(1+z)W'\succeq_{\rm c}(n-s)W/2$, then
\[
   w_{n-k-s+1}\leq \frac{n-k}{k-n/2}w_{n-k-s+2}
               \leq\frac{1+u}{1-u}w_{n-k-s+2},
\]
and
\[
                      [z^{n-k}]W(U_s+uB_s)\geq0.
\]
\end{lemma}
\end{samepage}
\begin{proof}
Comparing the coefficients of $z^h$ in $(1+z)W'$ and $(n-s)W/2$, we have $(h+1)w_{h+1}\geq((n-s)/2-h)w_h$.
When $n-k-s+1<0$, $w_{n-k-s+1}=0$. Otherwise, take $h=n-k-s+1$; then $h+1\leq n-k$ and $(n-s)/2-h=k-n/2+s/2-1\geq k-n/2>0$. Therefore $w_{n-k-s+1}\leq (n-k)w_{n-k-s+2}/(k-n/2)$. Moreover, from $u\geq4(n-k)/n-1$ we obtain $(n-k)/(k-n/2)\leq(1+u)/(1-u)$.
Write $e=(-q)^s$. In $U_s+uB_s$, the coefficients of $z^{s-1}$ and $z^{s-2}$ are at least $u-e$ and $u+e$, respectively. The coefficient of $z^{s-1}$ is $u-e+\mathbf{1}_{\{s\geq3\}}u(1-a^2)$.
When $s\geq3$, the constant term is at least $u(2+a^2)-a^s\geq0$, because $a^s\leq a^2$ and $u>1/3$.
For $1\leq h\leq s-2$, the coefficient of $z^h$ is also nonnegative, because
\[
 [z^h]B_s=\binom{s-1}h+(1+a^2)\binom{s-2}h
                      +(1-a^2)\binom{s-2}{h-1}\geq3 .
\]
Here $\binom{s-1}h\geq s-1\geq2$, $\binom{s-2}h\geq1$, and $|[z^h]U_s|\leq1$, so $[z^h](U_s+uB_s)\geq3u-1>0$.
When $s=2$, the constant term is $u+a^2$. Therefore, if $e\leq u$, then all coefficients of $U_s+uB_s$ are nonnegative, so $[z^{n-k}]W(U_s+uB_s)\geq0$.
Assume $e>u$. Since $(e+u)(1-u)-(e-u)(1+u)=2u(1-e)\geq0$, the preceding inequality for $w_{n-k-s+1}$ gives
\[
 (e-u)w_{n-k-s+1}\leq(e-u)\frac{1+u}{1-u}w_{n-k-s+2}
       \leq (e+u)w_{n-k-s+2}.
\]
All coefficients of $U_s+uB_s$ other than those of $z^{s-1}$ and $z^{s-2}$ are nonnegative. Therefore
\[
 [z^{n-k}]\bigl(W(U_s+uB_s)\bigr)
 \geq (u-e)w_{n-k-s+1}+(u+e)w_{n-k-s+2}\geq0.\qedhere
\]
\end{proof}

\begin{lemma}\label{lem12}
Assume $a=|q|<1$. Let $d$ be a nonnegative integer and let $s_1,\ldots,s_d$ be positive integers. Set $P_0=\prod_{\nu=1}^d R_{s_\nu}(z;\xi_\nu)$ and $N_0=\sum_{\nu=1}^d s_\nu$,
where $\xi_\nu=0$ if $s_\nu=1$ and $\xi_\nu=q^{s_\nu}$ if $s_\nu\geq2$. For the empty product, we take $P_0=1$ and $N_0=0$.
Let $r_h=[z^h]P_0$. Then for $1\leq h\leq(N_0+1)/2$, we have
\[
        (h-m)r_h\leq (N_0-m-h+1)r_{h-1},
\]
where, if $q<0$, $m$ is the number of indices $\nu$ for which $s_\nu\geq3$ and $s_\nu$ is odd. Otherwise, $m=0$.
In addition, when $h>(N_0+1)/2$, we have $r_h\leq r_{h-1}$.
\end{lemma}
\begin{proof}
When $h>N_0$, $r_h=0$, so $r_h\leq r_{h-1}$. Assume below that $1\leq h\leq N_0$. Since $m\leq N_0/3$, when $h\leq m$ we have $(h-m)r_h\leq0\leq(N_0-m-h+1)r_{h-1}$. We only consider the case $h>m$ below.
First replace each even-degree factor $R_{s_\nu}(z;q^{s_\nu})$ in $P_0$ successively by $(1+z)^{s_\nu}$. Since $|q|<1$, all coefficients of each factor before and after the replacement are positive. For $s\geq3$, the internal coefficients of $R_s(z;q^s)$ are binomial coefficients, and the coefficients at both ends are at most $2$. The log-concavity of binomial coefficients and $s^2\geq2\binom{s}{2}$ imply that the coefficient sequence of this factor is log-concave. For $s=2$, we have $4\geq(1+q^2)(1-q^2)$. Therefore, the coefficient sequences of all factors before and after the replacement are log-concave.
Fix one replacement, let the degree of the corresponding factor be $p$, and let $\mathbf{a}=(a_i)_{i=0}^p$ and $\mathbf{b}=(b_i)_{i=0}^p$ be the coefficient sequences before and after the replacement, respectively; let $\mathbf{g}=(g_j)$ be the coefficient sequence of the product of the remaining factors. Since
\[
 \frac{a_0}{b_0}=1+q^p,\qquad
 \frac{a_i}{b_i}=1\quad(1\leq i<p),\qquad
 \frac{a_p}{b_p}=1-q^p,
\]
and $p$ is even, we have $a_i b_j-a_j b_i\geq0$ whenever $i<j$. By Lemma \ref{lem5} (i), $(g_j)$ has no internal zeros and is log-concave. For $0\leq r<t$, let
\[
 E=\begin{bmatrix}
 g_r&g_{r-1}&\cdots&g_{r-p}\\
 g_t&g_{t-1}&\cdots&g_{t-p}
 \end{bmatrix},\qquad
 F=\begin{bmatrix}a_0&b_0\\ \vdots&\vdots\\ a_p&b_p\end{bmatrix}.
\]
By Lemma \ref{lem2} (ii) and Lemma \ref{lem5} (ii), we obtain
\begin{align*}
 &(\mathbf{g}*\mathbf{a})_r(\mathbf{g}*\mathbf{b})_t-(\mathbf{g}*\mathbf{a})_t(\mathbf{g}*\mathbf{b})_r=\operatorname{det}(EF)\\
 &\quad=\sum_{0\leq i<j\leq p}
 (g_{r-i}g_{t-j}-g_{r-j}g_{t-i})(a_i b_j-a_j b_i)\geq0.
\end{align*}
Take $r=h-1$ and $t=h$. Since $(\mathbf{g}*\mathbf{a})_{h-1}$ and $(\mathbf{g}*\mathbf{b})_{h-1}$ are both positive, we have
\[
 \frac{(\mathbf{g}*\mathbf{a})_h}{(\mathbf{g}*\mathbf{a})_{h-1}}\leq\frac{(\mathbf{g}*\mathbf{b})_h}{(\mathbf{g}*\mathbf{b})_{h-1}}.
\]
Let $\widetilde P$ be the product obtained after replacing all even-degree factors, and let $\widetilde r_h=[z^h]\widetilde P$. Applying the above inequality successively to each replacement gives $r_h/r_{h-1}\leq\widetilde r_h/\widetilde r_{h-1}$.
The coefficient sequences of all factors after replacement are symmetric and log-concave. By Lemma \ref{lem5} (i), the coefficient sequence of the product of any collection of these factors is log-concave and has no internal zeros, and hence is unimodal. Moreover, the coefficient sequences of all factors are symmetric, so the coefficient sequence of the product is also symmetric. When $h>(N_0+1)/2$, we have $\widetilde r_h\leq\widetilde r_{h-1}$, and hence $r_h\leq r_{h-1}$.
Denote by $\widetilde R_s$ the factor of degree $s$ in $\widetilde P$. When $s$ is an odd integer not less than $3$ and $q<0$, let $\varepsilon_s=1$; in all other cases, let $\varepsilon_s=0$.
Let
\[
 D_s=z(1+z)\widetilde R_s'-\bigl(\varepsilon_s+(s-\varepsilon_s)z\bigr)\widetilde R_s.
\]
Write $\rho_j=[z^j]\widetilde R_s$. Comparing coefficients gives
\[
 [z^h]D_s=(h-\varepsilon_s)\rho_h-(s+1-h-\varepsilon_s)\rho_{h-1}.
\]
Since $\rho_j=\rho_{s-j}$, we have $[z^h]D_s=-[z^{s+1-h}]D_s$.
We next prove that $[z^h]D_s\leq0$ when $0\leq h\leq(s+1)/2$.
If $\widetilde R_s=(1+z)^s$, then $D_s=0$. If $s\geq3$ is odd and $\varepsilon_s=0$, then $D_s=s q^s(z^s-z)$.
If $s\geq3$ is odd and $\varepsilon_s=1$, then the constant term is $-(1+q^s)$, the coefficient of the linear term is $-(s-1)(1+q^s)$, and for $2\leq h\leq(s+1)/2$, the coefficient of $z^h$ is
$\binom{s}{h-1}-\binom{s}{h}\leq0$.
Let $Q$ be the product of the remaining factors; then $\deg Q=N_0-s$. For $0\leq\ell<(s+1)/2$ and $h\leq(N_0+1)/2$, we have
\[
 h-(s+1-\ell)<h-\ell,\qquad (h-\ell)+\big(h-(s+1-\ell)\big)\leq N_0-s.
\]
By the symmetry and unimodality of the coefficient sequence of $Q$, we have $[z^{h-\ell}]Q\geq[z^{h-(s+1-\ell)}]Q$. Since the coefficients of $D_s$ at indices $\ell$ and $s+1-\ell$ are negatives of each other and $[z^{(s+1)/2}]D_s=0$ when $s$ is odd, we obtain
\[
 [z^h](D_s Q)=\sum_{0\leq \ell<(s+1)/2}
 ([z^\ell]D_s)\bigl([z^{h-\ell}]Q-[z^{h-(s+1-\ell)}]Q\bigr)\leq0.
\]
For each $\nu$, let $Q_\nu$ be the product of all factors except the $\nu$-th factor. Since $\sum_{\nu=1}^d\varepsilon_{s_\nu}=m$ and $\sum_{\nu=1}^d s_\nu=N_0$, we have
\[
 \sum_{\nu=1}^d D_{s_\nu}Q_\nu=z(1+z)\widetilde P'-\bigl(m+(N_0-m)z\bigr)\widetilde P.
\]
When $h\leq(N_0+1)/2$, the coefficient of $z^h$ in each product on the left-hand side is nonpositive. Comparing the coefficients of $z^h$ on both sides gives
\[
 (h-m)\widetilde r_h\leq(N_0-m-h+1)\widetilde r_{h-1}.
\]
When $m<h\leq(N_0+1)/2$, from $\widetilde r_{h-1}>0$ and the relation between the ratios of adjacent coefficients before and after replacement, we obtain
\[
 (h-m)r_h\leq (h-m)\frac{\widetilde r_h}{\widetilde r_{h-1}}r_{h-1}
 \leq (N_0-m-h+1)r_{h-1}.\qedhere
\]
\end{proof}

\begin{lemma}\label{lem13}
Let $H(G)=\beta D(G)+\gamma A(G)$, where $\beta>0$ and $|\gamma|\leq\beta$. For $0\leq h\leq n-1$, write $A_h=\operatorname{Imm}_{(n-h,1^h)}(H(G))$, and set $A_{-1}=A_n=0$. Assume $1\leq k\leq n$ and $A_{n-k}>0$, and let $U=A_{n-k}/(A_{n-k-1}+A_{n-k})$, $W=A_{n-k}/(A_{n-k}+A_{n-k+1})$. Then
\[
 U+W\leq1+\frac2n.
\]
\end{lemma}
\begin{proof}
Since $A_{n-k}>0$, $G$ has no isolated vertices; otherwise $H(G)$ would have a zero row. For each $0\leq h\leq n-1$, let $\lambda_h=(n-h,1^h)$. Taking $T=V$ and the partition $\lambda_h$ in identity \eqref{eq2} of Lemma \ref{lem10}, and then using Lemma \ref{lem1} (ii) and Lemma \ref{lem8}, we obtain
\[
 A_h=\beta^n\left(\prod_{i\in V}d_i\right)\binom{n-1}{h}p_V^{(\lambda_h)}(M)
    =\beta^n\left(\prod_{i\in V}d_i\right)[z^h]\mathbb E F_V(z)\geq0.
\]
For indices $r$ $(0\leq r\leq n)$ satisfying $A_{r-1}+A_r>0$, let $u_r=A_r/(A_{r-1}+A_r)$. Since $A_{n-k}>0$, we have $U=u_{n-k}$ and $W=1-u_{n-k+1}$. Therefore
\[
 U+W\leq1+\frac2n\quad\Longleftrightarrow\quad
 u_{n-k}-u_{n-k+1}\leq\frac2n.
\]
We next estimate the difference between these two adjacent ratios. From the above expression for $A_h$, we have
\[
 \sum_{h=0}^{n-1} A_h z^h
    =\beta^n\left(\prod_{i\in V}d_i\right)\mathbb E F_V(z).
\]
For each pointing, consider the connected components of its underlying undirected graph. Each component has exactly one directed cycle. Indeed, the vertex sequence determined by starting from any vertex and following directed edges must contain a repeated vertex, and hence must enter a directed cycle. The sequences determined by the two endpoints of each directed edge eventually enter the same directed cycle.
Therefore, the contribution of each component with $m$ vertices and cycle length $s$ to $(1+z)F_V(z)$ is
\[
                    R_s(z;q^s)(1+z)^{m-s}.
\]
After grouping pointings, we can express $\sum_h A_h z^h$ as a nonnegative linear combination of polynomials
\[
         F(z)=\frac1{1+z}\prod_{\nu=1}^d \mathcal R_\nu(z).
\]
For each $\nu$, both $\mathcal R_\nu$ and $\mathcal R_\nu/(1+z)$ have nonnegative coefficients.
If $R=\mathcal R_\nu$, write
\[
  r_t=[z^t]R,\qquad g_t=[z^t]\frac{R}{1+z},\qquad
   w(t)=\frac{g_t}{r_t}\quad(r_t>0).
\]
We will prove below that the coefficient sequence $(r_t)$ of each factor has no internal zeros and is log-concave, and for each factor we will choose a constant $b_\nu>0$ such that
\[
     w(t)-w(t+1)\leq \frac1{b_\nu}\quad(r_t r_{t+1}>0),
             \qquad \sum_{\nu=1}^d b_\nu\geq \frac n2 .
\]

Fix the vertex sets of the connected components. The set of pointings with this component partition is in bijection with the Cartesian product of the sets of connected pointings on the components. This correspondence maps each pointing to the ordered tuple of its restrictions to the components, and the inverse maps such an ordered tuple to the union of the pointings on the components. Since every pointing occurs with probability $\prod_{i\in V}d_i^{-1}$ and the contributions of the components are multiplied together, summing over pointings with this partition is equivalent to summing over connected pointings on each component separately and then taking the product.
For components that are directed cycles of length $s$ with $s\geq3$, the value $b_\nu=(s-1)/2$ chosen below for a single cycle factor is less than $m/2=s/2$. In general, one cannot simply take $b_\nu=s/2$. For example, when $s=3$ and $q=-1$, we have
\[
 R_3(z;-1)=3z+3z^2,\qquad \frac{R_3(z;-1)}{1+z}=3z.
\]
Then $w(1)-w(2)=1>2/3$. For this reason, when $m=s\geq3$, we group each directed cycle together with the $s$ pointings constructed as follows. For each vertex $v$ on the cycle, let $u\to w\to v$ be the directed path of length $2$ on the cycle ending at $v$. Change only the outgoing edge of $w$ from $w\to v$ to $w\to u$, leaving all other outgoing edges unchanged.
The resulting component consists of a directed path and a directed $2$-cycle at its end, and $v$ is the unique vertex of indegree zero in the component. Therefore, the pointings corresponding to different $v$ are distinct. In the trajectory starting at $v$, the first edge whose head has already been visited is precisely the new edge. Redirecting this edge to $v$ uniquely recovers the original directed cycle.
Thus these groups are pairwise disjoint. The remaining connected pointings form singleton groups. When $q\geq0$, take $\xi_s=1$. When $q<0$, take $\xi_s=(-1)^s$. Write $a=|q|$. The sum of the factors of the above group of $s+1$ pointings is
\begin{align*}
 &R_s(z;q^s)+s(1+z)^{s-2}R_2(z;q^2)\\
 &\quad=a^s B_s^*(z)+\big(1-a^s+s(1-a^2)\big)(1+z)^s
            +2s(a^2-a^s)(1+z)^{s-1},\\
 &B_s^*(z)=R_s(z;\xi_s)+2s(1+z)^{s-1}.
\end{align*}
Since $0\leq a^s\leq a^2\leq1$, the coefficients $a^s$, $1-a^s+s(1-a^2)$, and $2s(a^2-a^s)$ are all nonnegative.
For pointings not merged as above, expand
\[
       R_s(z;q^s)=(1-a^s)(1+z)^s+a^s R_s(z;\xi_s)
\]
and write $(1+z)^\ell$ as the product of $\ell$ factors $1+z$. When $s=2$, $R_2(z;1)=2(1+z)$, and the constant $2$ is absorbed into the corresponding coefficient.
Therefore, $\mathcal R_\nu$ is either $1+z$, $R_s(z;\xi_s)$, or $B_s^*(z)$, with $s\geq3$ in the last two cases. We now prove separately that the coefficient sequences $(r_t)$ of these three types of factors have no internal zeros and are log-concave, and determine $b_\nu>0$ such that whenever $r_t r_{t+1}>0$, we have $w(t)-w(t+1)\leq1/b_\nu$.
When $\mathcal R_\nu=1+z$, $r_0=r_1=1$ and $w(0)-w(1)=1-0=1$; take $b_\nu=1$.
For $R_s(z;\xi_s)$ $(s\geq3)$, take $b_\nu=(s-1)/2$. Since $r_t=\binom st$ $(1\leq t\leq s-1)$ and $r_0,r_s\in\{0,2\}$, the log-concavity of binomial coefficients and $s^2\geq2\binom s2$ imply that $(r_t)$ has no internal zeros and is log-concave.
When $r_0>0$, $w(0)=1$. When $r_s>0$, $w(s)=0$. For $1\leq t\leq s-1$, we have
\[
                w(t)=1-\frac ts+\frac{(-1)^t\xi_s}{\binom st}.
\]
If $r_0>0$, then $w(0)-w(1)=(1+\xi_s)/s\leq2/s$. If $r_s>0$, then $w(s-1)-w(s)=(1+(-1)^{s-1}\xi_s)/s\leq2/s$. If $1\leq t\leq s-2$, then the adjacent difference is at most
\[
            \frac1s+\frac1s+\frac1{\binom s2}=\frac{2}{s-1}=\frac1{b_\nu}.
\]
This is because at least one of $\binom st$ and $\binom s{t+1}$ is not less than $\binom s2$, and the other is not less than $s$.
For $B_s^*$, take $b_\nu=s/2$. Both it and the polynomial obtained by dividing it by $1+z$ have nonnegative coefficients, and
\[
 r_0=2s+1+\xi_s,\quad
 r_s=1-(-1)^s\xi_s,\quad
 r_t=\binom st\big(1+2(s-t)\big)\quad(1\leq t\leq s-1).
\]
The sequence $\binom st(1+2(s-t))$ is the entrywise product of two log-concave sequences. At $t=1$ or $t=s-1$, the binomial coefficients in it satisfy
$\binom st^2\geq 2\binom s{t-1}\binom s{t+1}$. Since $s\geq3$, at most one of $r_{t-1},r_{t+1}$ is an endpoint term. Moreover, $r_0\leq2(1+2s)$ and $r_s\leq2$, so $r_t^2\geq r_{t-1}r_{t+1}$ holds for all $1\leq t\leq s-1$. Since $r_1,\ldots,r_{s-1}$ are all positive, $(r_t)$ has no internal zeros.
From $g_t=\binom{s-1}t+2s\binom{s-2}t+\xi_s(-1)^t$ $(1\leq t\leq s-1)$, we obtain
\[
 w(t)=1-\frac{t}{s-1}
       +\frac{t}{s(s-1)(1+2(s-t))}
       +\frac{(-1)^t\xi_s}{\binom st(1+2(s-t))}.
\]
Here $t/[s(s-1)(1+2(s-t))]$ increases with $t$. When $1\leq t\leq s-2$, we have $r_t\geq5s$ and $r_{t+1}\geq3s$. Therefore, when $s\geq4$,
\[
       w(t)-w(t+1)\leq \frac1{s-1}+\frac1{5s}+\frac1{3s}
                              \leq\frac2s .
\]
When $s=3$, the only internal difference $w(1)-w(2)$ is $7/15-2/9$ for $\xi_3=1$ and $3/5$ for $\xi_3=-1$. Neither value exceeds $2/3$.
At the left endpoint, $w(0)-w(1)\leq 1/(s-1)+1/(s(2s-1))\leq 2/s$. If $r_s>0$, then $w(s)=0$ and $w(s-1)\leq2/(3s)$. Therefore, for any two adjacent positive coefficients $r_t,r_{t+1}$ of $B_s^*$, we have $w(t)-w(t+1)\leq2/s=1/b_\nu$.

Now compute $\sum b_\nu$ for each component with $m$ vertices.
For groups consisting of $s+1$ pointings, we have $m=s$. The sums of $b_\nu$ corresponding to the factors $B_s^*$, $(1+z)^s$, and $(1+z)^{s-1}$ are $s/2$, $s$, and $s-1$, respectively, all not less than $m/2$.
Consider the unique pointing in each singleton group. If its directed cycle has length $2$, then after expansion there are at least $m-1$ factors $1+z$, and the corresponding sum of $b_\nu$ is at least $m-1\geq m/2$.
If the cycle length is $s\geq3$, then $m\geq s+1$, because when $m=s$ this pointing is grouped with the other $s$ pointings. In this case, the sum of $b_\nu$ of all factors is at least
\[
                   \frac{s-1}2+m-s\ \geq\ \frac m2 .
\]
Summing over all components gives $\sum_{\nu=1}^d b_\nu\geq n/2$. In each expansion term, every component provides at least one factor, and the sum of the degrees of the corresponding factors does not exceed the number of vertices in that component. Hence $d\geq1$ and $\deg F\leq n-1$. Also, for each $\nu$, both $\mathcal R_\nu$ and $\mathcal R_\nu/(1+z)$ have nonnegative coefficients, so all coefficients of $F$ are nonnegative.
Fix an expansion term $F$, and let $f_h=[z^h]F$; for $h<0$ or $h>n-1$, take $f_h=0$. First assume $f_{n-k}>0$. For the $\nu$-th factor, denote the corresponding $r_t,g_t,w(t)$ by $r_{\nu,t},g_{\nu,t},w_\nu(t)$, respectively. When $j\in\{n-k,n-k+1\}$, from $\prod_\nu\mathcal R_\nu(z)=(1+z)F(z)$ we know that
\[
 \sum_{t_1+\cdots+t_d=j}\prod_{\nu=1}^d r_{\nu,t_\nu}=f_{j-1}+f_j>0.
\]
Assign probability $\prod_\nu r_{\nu,t_\nu}/(f_{j-1}+f_j)$ to each vector $(t_1,\ldots,t_d)$ of nonnegative integers satisfying $t_1+\cdots+t_d=j$.
Let $\mathbb P_j$ and $\mathbb E_j$ denote the probability and expectation under this distribution, respectively. Since $r_{\nu,t}=g_{\nu,t}+g_{\nu,t-1}$ and both terms are nonnegative, $r_{\nu,t}=0$ implies $g_{\nu,t}=0$. In this case we adopt the convention $w_\nu(t)=0$; then $r_{\nu,t}w_\nu(t)=g_{\nu,t}$ for all $t$. Therefore
\[
 \mathbb E_j w_\nu(t_\nu)
 =\frac{[z^j]\Bigl(\dfrac{\mathcal R_\nu(z)}{1+z}
             \prod_{\mu\ne\nu}\mathcal R_\mu(z)\Bigr)}{f_{j-1}+f_j}
 =\frac{f_j}{f_{j-1}+f_j}.
\]
We next compare the marginal distributions of each coordinate under the two distributions. For each $\nu$, as $j$ increases from $n-k$ to $n-k+1$, the coordinate $t_\nu$ does not decrease in the usual stochastic order.
Indeed, let $\delta_h$ be the coefficient of $z^h$ in the product of the remaining factors. When $d=1$, this product is $1$. When $d>1$, the coefficient sequences of all factors have no internal zeros and are log-concave. Hence by Lemma \ref{lem5} (i), $(\delta_h)$ has no internal zeros and is log-concave. Note that
\[
 \mathbb P_j(t_\nu=t)=\frac{r_{\nu,t}\delta_{j-t}}{f_{j-1}+f_j}.
\]
For $0\leq t<u$, taking row indices $n-k,n-k+1$ and column indices $t,u$ in Lemma \ref{lem5} (ii) gives
\[
 \delta_{n-k-t} \delta_{n-k+1-u}\geq \delta_{n-k+1-t} \delta_{n-k-u}.
\]
Multiplying both sides by $r_{\nu,t}r_{\nu,u}$, summing over all $t,u$ satisfying $t\leq \ell<u$, and then dividing by $(f_{n-k-1}+f_{n-k})(f_{n-k}+f_{n-k+1})$, we obtain
\[
 \mathbb P_{n-k}(t_\nu\leq \ell)\mathbb P_{n-k+1}(t_\nu>\ell)
 \geq\mathbb P_{n-k+1}(t_\nu\leq \ell)\mathbb P_{n-k}(t_\nu>\ell).
\]
Substituting $\mathbb P_j(t_\nu\leq \ell)=1-\mathbb P_j(t_\nu>\ell)$ gives $\mathbb P_{n-k+1}(t_\nu>\ell)\geq\mathbb P_{n-k}(t_\nu>\ell)$.
Since $(r_{\nu,t})_t$ has no internal zeros, its support is an integer interval. By the adjacent-difference inequality satisfied by the factor, the function $\varphi_\nu(t)=w_\nu(t)+t/b_\nu$ is nondecreasing on the support of $(r_{\nu,t})_t$. Let $t_0$ be the left endpoint of this support; then
\[
 \mathbb E_j\varphi_\nu(t_\nu)=\varphi_\nu(t_0)
    +\sum_\ell\big(\varphi_\nu(\ell+1)-\varphi_\nu(\ell)\big)\mathbb P_j(t_\nu>\ell),
\]
where the sum is only over adjacent $\ell,\ell+1$ in the support. Hence $\mathbb E_{n-k}\varphi_\nu(t_\nu)\leq\mathbb E_{n-k+1}\varphi_\nu(t_\nu)$. Substituting $\varphi_\nu(t)=w_\nu(t)+t/b_\nu$ and $\mathbb E_j w_\nu(t_\nu)=f_j/(f_{j-1}+f_j)$ gives
\[
 \frac{f_{n-k}}{f_{n-k-1}+f_{n-k}}+\frac{f_{n-k}}{f_{n-k}+f_{n-k+1}}-1
 \leq\frac{\mathbb E_{n-k+1}t_\nu-\mathbb E_{n-k} t_\nu}{b_\nu}.
\]
Multiply both sides by $b_\nu$ and sum over $\nu$. Since $\sum_\nu t_\nu=j$, the sum on the right-hand side equals $(n-k+1)-(n-k)=1$. Dividing the resulting inequality by $\sum_\nu b_\nu$, and using $1/\sum_\nu b_\nu\leq2/n$, we obtain
\[
 \frac{f_{n-k}}{f_{n-k-1}+f_{n-k}}+\frac{f_{n-k}}{f_{n-k}+f_{n-k+1}}\leq1+\frac2n .
\]

Finally, express $\sum_h A_hz^h$ as a nonnegative linear combination of the above polynomials $F$. Write $f_h(F)=[z^h]F$; then $A_h=\sum_F a_F f_h(F)$, where $a_F\geq0$. For $\varepsilon\in\{-1,1\}$, let $x_F=f_{n-k}(F)$ and $y_F=f_{n-k}(F)+f_{n-k+\varepsilon}(F)$. Since all $f_h(F)$ are nonnegative, $y_F=0$ implies $x_F=0$, and $\sum_F a_F y_F=A_{n-k}+A_{n-k+\varepsilon}>0$. For all terms with $y_F>0$, apply the Cauchy--Schwarz inequality (Horn and Johnson, \cite{hj}) to $\sqrt{a_Fy_F}$ and $\sqrt{a_F}x_F/\sqrt{y_F}$. Omitting the terms with $x_F=0$ on the right-hand side gives
\[
  \frac{A_{n-k}^2}{A_{n-k}+A_{n-k+\varepsilon}}\leq
            \sum_{F:\,f_{n-k}(F)>0} a_F\frac{f_{n-k}(F)^2}{f_{n-k}(F)+f_{n-k+\varepsilon}(F)}.
\]
We add the inequalities obtained for $\varepsilon=-1$ and $\varepsilon=1$. For each $F$ with $f_{n-k}(F)>0$, we factor out $a_F f_{n-k}(F)$ from the two corresponding terms. Since the sum of the two ratios for each such $F$ is at most $1+2/n$, we obtain
\[
 A_{n-k}(U+W)\leq\left(1+\frac2n\right)\sum_{F:\,f_{n-k}(F)>0}a_F f_{n-k}(F)
 =\left(1+\frac2n\right)A_{n-k}.
\]
Since $A_{n-k}>0$, it follows that $U+W\leq1+2/n$. For $n=2m$, let $G=mK_2$ be the union of $m$ disjoint edges and take $\beta=1$ and $\gamma=\pm1$. In the unique pointing of $G$, each edge forms a directed $2$-cycle. Since $R_2(z;1)=2(1+z)$, the above expression for $A_h$ gives $A_h=2^m\binom{m-1}{h}$ and hence $u_r=(m-r)/m$ for $0\leq r\leq m$. Thus, for $0\leq n-k\leq m-1$, we have \mbox{$U+W=1+u_{n-k}-u_{n-k+1}=1+1/m=1+2/n$}.
\end{proof}

\begin{lemma} (Heyfron, \cite{hey})\label{lem14}
Let $B$ be an $n\times n$ positive semidefinite Hermitian matrix. For any integer $h$ $(1\leq h\leq n-1)$, we have
\[
 \frac{\operatorname{Imm}_{(n-h+1,1^{h-1})}(B)}{\binom{n-1}{h-1}}
 \geq
 \frac{\operatorname{Imm}_{(n-h,1^h)}(B)}{\binom{n-1}{h}}.
\]
\end{lemma}

\section{Proof of Theorem \ref{thm1}}\label{sec3}

\interdisplaylinepenalty=10000\relax
Fix an integer $k$ $(1\leq k\leq n)$, let $\lambda=(k,1^{n-k})$, and write $c_r=c_{k,r}(H(G))$. By Lemma \ref{lem1} (i) and Lemmas \ref{lem8} and \ref{lem10}, for $0\leq r\leq n$ we have
\[
 c_r=f^\lambda\sum_{|S|=r}p_S(M)\prod_{i\in S}\beta d_i\geq0.
\]
Thus $\bigl|[x^{n-r}]\operatorname{Imm}_\lambda(xI_n-H(G))\bigr|=c_r$. It therefore suffices to consider the sequence $(c_r)_{r=0}^n$.
If $r\geq1$ and $c_r>0$, then there is an $r$-element subset $S$ such that $p_S(M)>0$ and, for every $i\in S$, $d_i>0$. Choose any $i\in S$. By Lemma \ref{lem10}, $0<p_S(M)\leq2p_{S-i}(M)$. Hence the term corresponding to $S-i$ in the expansion of $c_{r-1}$ is also positive, so $c_{r-1}>0$. Since $c_0=f^\lambda>0$, the coefficient sequence has no internal zeros.

We first prove that when $a<1$, the sequence $(r!c_r)_{r=0}^{n-1}$ is log-concave. To this end, we apply Lemma \ref{lem7} with the permanents and determinants of the principal submatrices as weights to show that $F_P$ and $F_D$, respectively, are Lorentzian polynomials.

For $F_P$, take $b=n$ and $\omega_S=\pi_S=\operatorname{per} M[S]$ in Lemma \ref{lem7}. By Lemma \ref{lem9}, $\pi_S\geq1$. Fix a vertex set $S\subseteq V$ with $|S|\leq n-2$ and let $R=V\setminus S$. For $i,j\in R$ with $i\ne j$, we have $B_\omega(S)_{ij}=-D_{ij}(S)/(R_i(S)R_j(S))$. By Lemma \ref{lem9}, $R_i(S),R_j(S)\geq1$ and $0\leq T_{ji}(S)\leq1$. Thus
\[
 \sum_{j\in R\setminus\{i\}}|B_\omega(S)_{ij}|
 \leq\sum_{j\in R\setminus\{i\}}T_{ij}(S)T_{ji}(S)
 \leq\sum_{j\in R}T_{ij}(S)\leq1.
\]
Since $B_\omega(S)$ is real symmetric and $B_\omega(S)_{ii}=1$, Lemma \ref{lem4} (ii) implies that $B_\omega(S)$ is positive semidefinite. By Lemma \ref{lem7}, $F_P$ is a Lorentzian polynomial.

For $F_D$, take $b=n$ and $\omega_S=\delta_S=\det M[S]$ in Lemma \ref{lem7}. By Lemma \ref{lem8} and Lemma \ref{lem4} (i), $M$ and all its nonempty principal submatrices are positive definite, so $\delta_S>0$. Let $J$ be the Schur complement of $M[S]$ in $M$. When $S=\varnothing$, take $J=M$. When $S\ne\varnothing$, Lemma \ref{lem4} (iv) implies that $J$ is positive definite. For distinct $i,j\in R$, applying the determinant identity in part (iv) of that lemma to $M[Si]$ and $M[Sij]$, respectively, gives
\[
 \frac{\delta_{Si}}{\delta_S}=J_{ii},\qquad
 \frac{\delta_{Sij}}{\delta_S}=J_{ii}J_{jj}-|J_{ij}|^2\quad(i\ne j).
\]
When $S=\varnothing$, both identities follow directly from $\delta_\varnothing=1$ and $J=M$. Let $\Lambda=\operatorname{diag}(J_{ii}^{-1}:i\in V\setminus S)$. Since $B_\omega(S)_{ij}=|J_{ij}|^2/(J_{ii}J_{jj})$, we have
\[
 B_\omega(S)=\Lambda(J\circ\overline J)\Lambda,
\]
where $\overline J$ denotes the entrywise complex conjugate of $J$. Since $J$ is positive definite, so is $\overline J$. By Lemma \ref{lem4} (iii), $J\circ\overline J$ is positive semidefinite. Thus for every $\mathbf v\in\mathbb C^{|R|}$, we have $\mathbf v^*B_\omega(S)\mathbf v=(\Lambda\mathbf v)^*(J\circ\overline J)(\Lambda\mathbf v)\geq0$. By Lemma \ref{lem4} (i), $B_\omega(S)$ is positive semidefinite. Lemma \ref{lem7} now implies that $F_D$ is also a Lorentzian polynomial.

Multiply $F_D$ by $F_P$ and delete all terms divisible by some $z_i^2$. Denote the resulting polynomial by $F$. By Lemma \ref{lem6} (ii) and (iii), $F$ is Lorentzian. The remaining terms correspond precisely to the pairs $(U,W)$ of vertex sets with $U\cap W=\varnothing$. Let $S=U\cup W$, so that $W=S\setminus U$. Since $F$ has degree $2n$ and the differential operator $\partial_x^k\partial_y^{n-k+1}$ has order $n+1$, applying this operator to $F$ and then setting $x=y=t$ yields the homogeneous polynomial of degree $n-1$
\begin{equation}\label{eq3}
 \sum_{|S|\leq n-1}z^S\,\frac{t^{n-1-|S|}}{(n-1-|S|)!}
  \sum_{U\subseteq S}\binom{n-1-|S|}{n-k-|U|}
                   \det M[U]\operatorname{per} M[S\setminus U] .
\end{equation}
In each term that survives differentiation, the exponents of $x,y$ are $n-k-|U|$ and $k-1-|S\setminus U|$, respectively, and their sum is $n-1-|S|$. Thus factoring out $t^{n-1-|S|}/(n-1-|S|)!$ gives the binomial coefficient in \eqref{eq3}.
By Lemma \ref{lem3}, the inner sum in \eqref{eq3} equals $f^\lambda p_S(M)$. By Lemma \ref{lem6} (ii), the polynomial in \eqref{eq3} is again Lorentzian. Setting $z_i=\beta d_i v$ and applying Lemma \ref{lem1} (i) and Lemma \ref{lem8}, we obtain the bivariate Lorentzian polynomial
\[
          \sum_{r=0}^{n-1}c_{k,r}(H(G))
                   \frac{t^{n-1-r}v^r}{(n-1-r)!}.
\]
Dividing the coefficient of $t^{n-1-r}v^r$ by $\binom{n-1}{r}$ gives $r!c_r/(n-1)!$. By Lemma \ref{lem6} (iv), the sequence $(r!c_r)_{r=0}^{n-1}$ is log-concave. Hence
\[
 rc_r^2\geq(r+1)c_{r-1}c_{r+1},\qquad 1\leq r\leq n-2 .
\]
Fix $G$ and $\beta>0$. Since the coefficients $c_r$ are polynomials in $q$, letting $q$ approach $1$ and $-1$ from within $(-1,1)$ shows by continuity that the above inequalities also hold when $a=1$.
Since the polynomial in \eqref{eq3} has degree $n-1$, it remains to prove that $c_{n-1}^2\geq c_{n-2}c_n$, with strict inequality when $c_{n-1}>0$. If $c_n=0$, then $c_{n-1}^2-c_{n-2}c_n=c_{n-1}^2\geq0$, with strict inequality when $c_{n-1}>0$. We now assume that $c_n>0$. Since the coefficient sequence has no internal zeros and $c_0>0$, we have $c_{n-1}>0$. Moreover, $c_n=\operatorname{Imm}_\lambda(H(G))$, and isolated vertices of $G$ would give rise to zero rows of $H(G)$. Thus $G$ has no isolated vertices.

We distinguish two cases according to the value of $k/n$. The application of Lemma \ref{lem11} in Case $1$ requires $u\geq4(n-k)/n-1$. For $u=8/15$, this condition is equivalent to $k/n\geq37/60$. In Case $2$, we need only $(k/n)^2+k/n<1$. Since
\[
 \left(\frac{37}{60}\right)^2+\frac{37}{60}=\frac{3589}{3600}<1,
\]
the ranges of validity of the two estimates overlap, and we choose $37/60$ as the dividing point.

\medskip
\noindent{\bf Case 1.} $37n/60\leq k\leq n$.

In this case, we use Lemma \ref{lem7} to prove that $(n-1)c_{n-1}^2\geq n c_{n-2}c_n$. Assume that $a<1$. For every $S\subseteq V$, abbreviate $p_S(M)$ to $p_S$. In Lemma \ref{lem7}, take $\omega_S=p_S(M)$. By Lemma \ref{lem10}, $\omega_S>0$.
Dividing the polynomial in \eqref{eq3} by $f^\lambda$ and applying Lemma \ref{lem3}, we obtain
\[
 \sum_{|S|\leq n-1}\omega_S\frac{t^{n-1-|S|}}{(n-1-|S|)!}z^S.
\]
This polynomial is again Lorentzian. By the necessity part of Lemma \ref{lem7} with $b=n-1$, for every vertex set $S$ satisfying $|S|\leq n-3$, the matrix $B_\omega(S)$ is positive semidefinite.
To apply Lemma \ref{lem7} with $b=n$, it remains to verify that when $|S|=n-2$, $B_\omega(S)$ is positive semidefinite. For $n=2$, this is the only case to check. Choose distinct vertices $i,j\in V$ and let $S=V\setminus\{i,j\}$. Then $B_\omega(S)$ is a real symmetric matrix of order two with both diagonal entries equal to $1$ and both off-diagonal entries equal to $1-p_Sp_{Sij}/(p_{Si}p_{Sj})$. The eigenvalues of $B_\omega(S)$ are $p_Sp_{Sij}/(p_{Si}p_{Sj})$ and $2-p_Sp_{Sij}/(p_{Si}p_{Sj})$. Since the former is positive, $B_\omega(S)$ is positive semidefinite if and only if
\begin{equation}\label{eq4}
                      p_Sp_{Sij}\leq 2p_{Si}p_{Sj}.
\end{equation}
If $p_{Si}\geq p_S$, then Lemma \ref{lem10} gives $p_Sp_{Sij}\leq2p_Sp_{Sj}\leq2p_{Si}p_{Sj}$. Similarly, if $p_{Sj}\geq p_S$, then \eqref{eq4} holds as well. Let
\[
 x_i=\frac{p_{Si}}{p_S}-1,\quad x_j=\frac{p_{Sj}}{p_S}-1,\qquad
 y_{ij}=\frac{p_{Sij}-p_{Si}-p_{Sj}+p_S}{p_S}.
\]
To prove \eqref{eq4}, it suffices to consider the case $x_i,x_j<0$.
Let $t=(n-k)/n$. To bound $y_{ij}$ by an affine function of $x_i,x_j$, we choose the constants $u,L,C$ as in the following table.
\[
 \begin{array}{c|ccc}
      &u&L&C\\ \hline
  0\leq t\leq 7/20 & 2/5 & 12/5 & 1\\
  7/20<t\leq23/60 & 8/15 & 5/3 & 9/10
 \end{array}
\]
The table gives $1/3<u<1$, $u\geq 4t-1$, $L\geq1$, and
\[
   Lu\leq C\leq 1-\frac{(2-L+u)^2}{8},\qquad
        C\geq\min\{1,3(1-2t)\}.
\]
Indeed, the first row gives $2-L+u=0$, and the second gives $Lu=8/9$ and $(2-L+u)^2/8=169/1800<1/10$.

We shall show that for every ordered pair $(i,j)$ with $i\ne j$,
\begin{equation}\label{eq5}
                 y_{ij}\leq C+Lx_i-u x_j .
\end{equation}
We first show how \eqref{eq5} implies \eqref{eq4}. Suppose that \eqref{eq5} holds for every ordered pair $(i,j)$ with $i\ne j$. When $x_i,x_j<0$, the symmetry of \eqref{eq4} in $i,j$ allows us to write $x_i=-w$, $x_j=-v$, where $w\geq v>0$. Then $p_{Sij}/p_S=1-w-v+y_{ij}$, so \eqref{eq4} is equivalent to
\[
 y_{ij}\leq1-w-v+2wv.
\]
Since $w\geq v$, $L\geq1$, and $C\leq1-(2-L+u)^2/8$, we have
\begin{align*}
 &1-w-v+2wv-(C-Lw+uv)\\*
 &\quad=(w-v)(L-1+2v)+1-C-(2-L+u)v+2v^2\\*
 &\quad\geq 1-C-(2-L+u)v+2v^2\\*
 &\quad\geq 2\left(v-\frac{2-L+u}{4}\right)^2\geq0 .
\end{align*}
It follows from \eqref{eq5} that $y_{ij}\leq C-Lw+uv\leq1-w-v+2wv$, which proves \eqref{eq4}.
We now prove \eqref{eq5}. Fix an ordered pair $(i,j)$ with $i\ne j$. For each pointing $O$, let
\begin{gather*}
 \Delta_i=F_{Si}-F_S,\qquad \Delta_j=F_{Sj}-F_S,\qquad
 \Delta_{ij}=F_{Sij}-F_{Si}-F_{Sj}+F_S ,\\
 K=C F_S+L\Delta_i-u\Delta_j-\Delta_{ij}.
\end{gather*}
By \eqref{eq2} and the definitions of $x_i,x_j,y_{ij}$, we have
\[
 [z^{n-k}]\mathbb E K=f^\lambda p_S(C+Lx_i-u x_j-y_{ij}).
\]
Since $f^\lambda p_S>0$, inequality \eqref{eq5} is equivalent to $[z^{n-k}]\mathbb E K\geq0$. All pointings are equally likely. Thus it suffices to partition them into groups and show that, in each group, the sum of the corresponding polynomials $K$ has a nonnegative coefficient of $z^{n-k}$.

We distinguish two cases according to whether $i$ and $j$ lie on the same directed cycle.

Suppose first that $i$ and $j$ do not lie on the same directed cycle. We begin with pointings in which $i$ and $j$ lie on distinct directed cycles. Among the pointings not yet assigned to a group, we then consider those in which $i$ lies on a directed cycle but $j$ does not. In each case we group the original pointing with the pointings obtained from it by redirecting edges as described below. The remaining pointings form singleton groups.

Suppose that $i$ and $j$ lie on distinct directed cycles in a pointing $O$. Let the lengths of these cycles be $p$ and $b$, respectively, where $p,b\geq2$. For each cycle of length at least $3$, we may either retain the cycle or replace one of its directed edges. If the cycle contains $u_0\in\{i,j\}$, write it as $u_0\to\cdots\to u_1\to u_2\to u_0$. Since $G$ is undirected and the vertices $u_1,u_2$ are adjacent, we may replace $u_2\to u_0$ by $u_2\to u_1$. This gives a directed cycle in $S$, namely the directed $2$-cycle $u_1\leftrightarrow u_2$. Directed $2$-cycles are always retained. We make these choices independently for the two cycles and group $O$ with all the resulting pointings.
These groups are pairwise disjoint. Indeed, in any pointing in such a group, the trajectories starting at $i$ and $j$ are disjoint. If the initial vertex of a trajectory lies on a directed cycle, that cycle was retained. Otherwise, the trajectory enters the directed $2$-cycle created by the replacement. Denote its vertices by $u_1,u_2$ in the order in which the trajectory first visits them. Redirecting the outgoing edge of $u_2$ to the initial vertex of the trajectory uniquely recovers the original directed cycle. Thus each pointing in the group uniquely determines $O$.
The replacement changes the outgoing edge of just one vertex on the original cycle, and both endpoints of the new edge still belong to that cycle's vertex set. Hence the factors outside the cycle remain unchanged. Let $P_0=\prod_\nu R_{s_\nu}(z;\xi_\nu)$ be the product of all factors outside the two cycles, including those corresponding to vertices on no cycle. Then $\sum_\nu s_\nu=n-p-b$.
If the original directed cycle of length $s$ is retained, the corresponding factor in $(1+z)F_S$ is $(1+z)^s$. When $s\geq3$, we may also replace one directed edge, in which case the corresponding factor is $(1+z)^{s-2}R_2(z;q^2)$. Summing over the permitted choices gives $(1+z)B_s$.
When we add $i$ or $j$ to $S$, the corresponding factor remains unchanged if an edge of the cycle has been replaced. If the original cycle has been retained, the increment in this factor is $q^s(1-(-z)^s)=(1+z)U_s$.
Since the choices for the two cycles are independent, only the term corresponding to the product of the two increments survives in $\Delta_{ij}$. Denote this group of pointings by $\mathcal A$. Summing the factors for each cycle separately, multiplying the two sums, and dividing by $1+z$, we obtain
\[
 \sum_{O\in\mathcal A}(F_S,\Delta_i,\Delta_j,\Delta_{ij})
   =(1+z)P_0\bigl(B_pB_b,U_pB_b,B_pU_b,U_pU_b\bigr).
\]
Hence the sum of $K$ over this group is
\begin{align*}
 &(1+z)P_0\bigl(C B_pB_b+L U_pB_b-uB_pU_b-U_pU_b\bigr)\\
 &\hspace{1cm}=(1+z)P_0\bigl((C-Lu)B_pB_b+(U_p+uB_p)(LB_b-U_b)\bigr).
\end{align*}
Let $W=(1+z)P_0(LB_b-U_b)$. Observe that
\[
 LB_b-U_b=(L-1)B_b+\frac{R_b(z;-q^b)}{1+z}
   +\mathbf1_{\{b\geq3\}}(1+z)^{b-2}\bigl(1+a^2+(1-a^2)z\bigr).
\]
Since $L\geq1$, each term on the right-hand side has nonnegative coefficients. Let $T=R_b(z;-q^b)/(1+z)$. By Lemma~\ref{lem10}, we have $(1+z)T'\succeq_{\rm c}(b/2-1)T$. The polynomials $(1+z)^{b-1}$ and $(1+z)^{b-2}(1+a^2+(1-a^2)z)$ satisfy the same inequality since $b-2\geq b/2-1$ and $1-a^2\geq0$. Hence $LB_b-U_b$ also satisfies this inequality. Lemma~\ref{lem10} further gives $(1+z)P_0'\succeq_{\rm c}(n-p-b)P_0/2$. By the product rule, we have $W\succeq_{\rm c}0$ and
\[
 (1+z)W'\succeq_{\rm c}
       \left(1+\frac{n-p-b}{2}+\frac b2-1\right)W=\frac{n-p}{2}W .
\]
If $n=p+b$, then $P_0=1$ and the inequality still holds. Applying Lemma~\ref{lem11} with $s=p$ gives $[z^{n-k}]\bigl(W(U_p+uB_p)\bigr)\geq0$. Since $C-Lu\geq0$ and the coefficients of $P_0,B_p,B_b$ are all nonnegative, we obtain
\[
 [z^{n-k}]\bigl((C-Lu)(1+z)P_0B_pB_b+W(U_p+uB_p)\bigr)\geq0.
\]
Among the pointings not yet assigned to a group, we next consider those in which $i$ lies on a directed cycle but $j$ does not. We make the same choices as above for the directed cycle through $i$ and group the resulting pointings together. Replacing an edge creates only one new cycle in $S$, a directed $2$-cycle, so $j$ still lies on no directed cycle. The trajectory starting at $i$ uniquely determines the original cycle. Hence these new groups are pairwise disjoint. If a pointing obtained by the replacement belonged to a previously formed group, the trajectories starting at $i$ and $j$ would be disjoint. Keeping the choice for $j$ unchanged and restoring only the original directed cycle through $i$ would therefore yield another pointing in that group. This contradicts the assumption that the original pointing had not yet been assigned to a group.
Let the cycle through $i$ have length $p$, and let $P_0$ be the product of the remaining factors. Then $\Delta_j=\Delta_{ij}=0$, and the sum of $K$ over this group is
\[
 P_0(CB_p+LU_p)=P_0\big((C-Lu)B_p+L(U_p+uB_p)\big).
\]
By Lemma~\ref{lem10}, we have $(1+z)P_0'\succeq_{\rm c}(n-p)P_0/2$. Apply Lemma~\ref{lem11} with $W=P_0$ and $s=p$. Since $C\geq Lu$ and $L>0$, we obtain
\[
 [z^{n-k}]\bigl(P_0(CB_p+LU_p)\bigr)
 \geq L[z^{n-k}]\bigl(P_0(U_p+uB_p)\bigr)\geq0.
\]
The remaining pointings form singleton groups. Consider any such pointing. If $j$ lies on a directed cycle but $i$ does not, changing the sign of the parameter in the corresponding cycle factor of $F_{Sj}$ gives $F_S-\Delta_j$. Thus
\[
 K=(C-u)F_S+u(F_S-\Delta_j)\succeq_{\rm c}0.
\]
If neither $i$ nor $j$ lies on a directed cycle, then $K=CF_S\succeq_{\rm c}0$.

Now suppose that $i$ and $j$ lie on the same directed cycle. Let $s$ be its length and $P_0$ the product of the remaining factors. In the notation of Lemma~\ref{lem12}, we have $N_0=n-s$. Since all the vertices of the cycle are present only when both vertices $i,j$ have been added to $S$, we have $\Delta_i=\Delta_j=0$, and hence
\[
             K=P_0\bigl(C(1+z)^{s-1}-U_s\bigr).
\]
If $C=1$, the polynomial in parentheses is $R_s(z;-q^s)/(1+z)$, so Lemma~\ref{lem10} gives $K\succeq_{\rm c}0$. By the values of $C$ in the table, it remains to consider $7/20<t\leq23/60$ and $C=9/10$.
From $m\leq N_0/3$ and Lemma~\ref{lem12}, we obtain
\[
 (1-C)r_{n-k}\leq (1+C)r_{n-k-1}.
\]
Indeed, if $n-k>(N_0+1)/2$, then $r_{n-k}\leq r_{n-k-1}$ and $0<C<1$ imply $(1-C)r_{n-k}\leq(1+C)r_{n-k-1}$. If $n-k\leq(N_0+1)/2$, then $n-k>7n/20>N_0/3\geq m$. Hence $1\leq n-k\leq N_0$. Since $|q|<1$, every coefficient of each factor of $P_0$, from the constant term to the leading term, is positive. Thus $r_{n-k}+r_{n-k-1}>0$. Applying Lemma~\ref{lem12} with $h=n-k$ and rearranging gives
\[
 (N_0+1-2m)(r_{n-k}-r_{n-k-1})
 \leq \bigl(N_0+1-2(n-k)\bigr)(r_{n-k}+r_{n-k-1}).
\]
Since $N_0+1-2m\geq(N_0+3)/3>0$, we obtain
\[
 \frac{r_{n-k}-r_{n-k-1}}{r_{n-k}+r_{n-k-1}}
 \leq\frac{N_0+1-2(n-k)}{N_0+1-2m}
 \leq\frac{3(N_0+1-2(n-k))}{N_0+3}
 \leq 3(1-2t)\leq C.
\]
The penultimate inequality follows from $N_0=n-s$, $n-k=nt$, and the estimate
\[
 (1-2t)(N_0+3)-\bigl(N_0+1-2(n-k)\bigr)
 =2+2t(s-3)\geq2(1-t)>0.
\]
The last inequality in the bound for the ratio follows from $t>7/20$ and $C=9/10$.

If $q^s=0$, then $U_s=0$. If $q^s<0$, then $s$ is odd and both the constant and leading coefficients of $U_s$ are negative. For $1\leq h\leq s-2$, we have $C\binom{s-1}{h}\geq2C>1$. Thus, whenever $q^s\leq0$, we have $K\succeq_{\rm c}0$.

Suppose that $q^s>0$. Fix $q$ and $P_0$. Let $K_\theta$ be the polynomial obtained from $K$ by replacing only the factor $q^s$ in $U_s$ by a parameter $\theta\in[0,1]$. Then $K_{q^s}=K$ and $K_0=CP_0(1+z)^{s-1}\succeq_{\rm c}0$. Since $K=(1-q^s)K_0+q^s K_1$, it suffices to prove that $[z^{n-k}]K_1\geq0$. In the expression $K_1=P_0\bigl(C(1+z)^{s-1}-\sum_{h=0}^{s-1}(-z)^h\bigr)$, the coefficient of $z^h$ in the polynomial in parentheses is $C\binom{s-1}h-(-1)^h$ for $0\leq h\leq s-1$. If $s$ is even, only the constant term can be negative, and the coefficient of the linear term is at least $1+C$. Therefore $[z^{n-k}]K_1\geq(1+C)r_{n-k-1}-(1-C)r_{n-k}\geq0$.

If $s$ is odd and at least $3$, let $h=n-k$. Since $q^s>0$, we have $q>0$ and $m=0$. When $h\leq(N_0+1)/2$, Lemma~\ref{lem12} and $h>7n/20$ give
\[
 r_h\leq\frac{N_0+1-h}{h}r_{h-1}
     \leq\frac{k}{h}r_{h-1}\leq2r_{h-1}.
\]
When $h>(N_0+1)/2$, Lemma~\ref{lem12} gives $r_h\leq r_{h-1}$, so $r_h\leq2r_{h-1}$ still holds. By Lemma~\ref{lem10} and the product rule, $(1+z)P_0'\succeq_{\rm c}(n-s)P_0/2$. Applying Lemma~\ref{lem11} with $W=P_0$ and using $h/n\leq23/60$, we obtain
\[
 r_{h-s+1}\leq\frac{h}{n/2-h}r_{h-s+2}\leq\frac{23}{7}r_{h-s+2}.
\]
In $K_1$, the polynomial multiplying $P_0$ has constant and leading coefficients both equal to $-1/10$, and all its other coefficients are nonnegative. In particular, the coefficients of $z$ and $z^{s-2}$ are both $1+C(s-1)\geq2$. When $s=3$, we have $z+z^{s-2}=2z$, and the linear coefficient is still at least $2$. Hence
\begin{align*}
 [z^h]K_1&\geq r_{h-1}+r_{h-s+2}-\frac1{10}(r_h+r_{h-s+1})\\*
 &\geq\frac45r_{h-1}+\frac{47}{70}r_{h-s+2}\geq0.
\end{align*}
Thus, when $q^s>0$, we also have $[z^{n-k}]K\geq0$.
Summing over all groups gives $[z^{n-k}]\mathbb E K\geq0$. Hence inequality \eqref{eq5} holds, and so does inequality \eqref{eq4}. It follows that the matrix $B_\omega(S)$ is positive semidefinite for every vertex set $S$ with $|S|\leq n-2$. Apply Lemma~\ref{lem7} with $b=n$ and $w_i=\beta d_i$. By Lemma~\ref{lem1} (i) and Lemma~\ref{lem8}, we have $a_r=c_r/f^\lambda$. Taking $r=n-1$ and multiplying both sides of the resulting inequality by $(f^\lambda)^2$, we obtain
\[
       (n-1)c_{n-1}^2\geq n c_{n-2}c_n .
\]
Fix $G$ and $\beta>0$. Since $G$ has no isolated vertices, for $|q|<1$ Lemmas~\ref{lem8} and~\ref{lem10} give $c_n=f^\lambda p_V(M)\prod_{i\in V}\beta d_i>0$. Thus the preceding inequality holds for every $q\in(-1,1)$. Since $c_{n-2},c_{n-1},c_n$ are polynomials in $q$, the inequality also holds at $q=\pm1$ by continuity. For parameter values satisfying $c_n>0$, we already know that $c_{n-1}>0$. Hence $c_{n-2}c_n\leq(n-1)c_{n-1}^2/n<c_{n-1}^2$.

\medskip
\noindent{\bf Case 2.} $1\leq k<37n/60$.
By Lemma \ref{lem3},
\[
 c_n=A_{n-k},\qquad c_{n-1}=X_{n-k,k-1},\qquad
 c_{n-2}=X_{n-k,k-2}+X_{n-k-1,k-1}.
\]
In the expansion of $c_{n-2}$, the first term involves determinants of the same order $n-k$ as those in the expression for $c_{n-1}$, whereas the second involves permanents of the same order $k-1$. We therefore fix each of these orders in turn and compare the square of $X_{n-k,k-1}$ with the product of the two adjacent terms. Both estimates below hold for $1\leq k\leq n$.

First suppose that $a<1$. Since $G$ has no isolated vertices, Lemma \ref{lem8} implies that $H(G)$ is positive definite. We have already proved that $F_P$ is Lorentzian. Replacing each $z_i$ in $F_P$ by $\beta d_i z_i$ and using $H(G)=(\beta D)^{1/2}M(\beta D)^{1/2}$ and Lemma \ref{lem6} (ii), we obtain the Lorentzian polynomial
\[
       \widetilde F_P(y,\mathbf z)=\sum_{W\subseteq V} \operatorname{per} H(G)[W]\frac{y^{n-|W|}}{(n-|W|)!}z^W.
\]
By Lemma \ref{lem4} (i), $H(G)$ has a positive definite square root $H(G)^{1/2}$. Lemma \ref{lem2} (i) gives
\begin{align*}
 T(x,\mathbf z)&=\det(xI_n+H(G)^{1/2}\operatorname{diag}(\mathbf z)H(G)^{1/2})\\
 &=\det(xI_n+\operatorname{diag}(\mathbf z)H(G))\\
 &=\sum_{U\subseteq V}\det H(G)[U]\,x^{n-|U|}z^U .
\end{align*}
Since all principal minors of $H(G)$ are positive, the coefficients of $T$ are nonnegative. Fix $z_1,\ldots,z_n$ with positive imaginary parts. If $x_0$ is a zero of $T(x,\mathbf z)$ as a polynomial in $x$, then there exists a nonzero vector $\mathbf v$ such that
\[
 \bigl(x_0I_n+H(G)^{1/2}\operatorname{diag}(\mathbf z)H(G)^{1/2}\bigr)\mathbf v=\mathbf 0.
\]
Let $\mathbf u=H(G)^{1/2}\mathbf v$. Since $\mathbf u\ne\mathbf 0$, multiplying both sides of the preceding equality on the left by $\mathbf v^*$ and taking imaginary parts gives
\[
 (\operatorname{Im}x_0)\mathbf v^*\mathbf v
       =-\sum_{i=1}^n(\operatorname{Im}z_i)|u_i|^2<0.
\]
Thus all zeros of $T(x,\mathbf z)$ in the variable $x$ lie in the open lower half-plane, so $T$ is real stable. By the Gauss--Lucas theorem (Rahman and Schmeisser, \cite{rs}), for every nonconstant polynomial, all zeros of its derivative lie in the convex hull of the zeros of the original polynomial. For $1\leq k<n$, repeated application of this theorem shows that all zeros of $\partial_x^kT(x,\mathbf z)$ also lie in the open lower half-plane. \mbox{For $k=n$, $\partial_x^nT(x,\mathbf z)=n!$.}

Hence, for every $1\leq k\leq n$, we have
\[
 E_{n-k}(\mathbf z)=[x^k]T(x,\mathbf z)
 =\frac1{k!}\left.\partial_x^kT(x,\mathbf z)\right|_{x=0}\ne0,
\]
so $E_{n-k}(\mathbf z)$ is real stable. Let
\[
       G_{n-k}(v,\mathbf z)=
           \sum_{|U|=n-k}\det H(G)[U]\,z^U\prod_{i\notin U}(v+z_i).
\]
If $v,z_1,\ldots,z_n$ have positive imaginary parts, then for each $i\in V$, the number $w_i=(1/v+1/z_i)^{-1}$ also has a positive imaginary part. Write $\mathbf w=(w_i)_{i\in V}$. Substituting $w_i=vz_i/(v+z_i)$ into $E_{n-k}(\mathbf w)$ and using the fact that each $U$ in the sum satisfies $|U|=n-k$, we obtain
\[
       G_{n-k}(v,\mathbf z)=v^{k-n}E_{n-k}(\mathbf w)\prod_{i\in V}(v+z_i)\ne0 .
\]
By Lemma \ref{lem6} (i), both $G_{n-k}$ and $T$ are Lorentzian. To extract the coefficient of $z^V$ in the product $G_{n-k}\partial_y^{n-k}\widetilde F_P$, we differentiate once with respect to each $z_i$ and then set $\mathbf z=\mathbf 0$. By Lemma \ref{lem6} (ii), this yields the binary Lorentzian polynomial
\[
       [z^V]\big(G_{n-k}(v,\mathbf z)\partial_y^{n-k}\widetilde F_P(y,\mathbf z)\big)
           =\sum_{c=0}^k X_{n-k,c}\frac{y^{k-c}}{(k-c)!}v^c .
\]
Indeed, if $|W|>k$, the corresponding term vanishes upon differentiation. If $|W|=c\leq k$, then $\partial_y^{n-k}$ sends $y^{n-c}/(n-c)!$ to $y^{k-c}/(k-c)!$. Since the exponent of each $z_i$ in $z^V$ is $1$, only terms with $U\cap W=\varnothing$ contribute to this coefficient. In $\prod_{i\notin U}(v+z_i)$, choosing $v$ for $i\in W$ and $z_i$ for $i\notin U\cup W$ gives $v^{|W|}z^{V\setminus(U\cup W)}$.
Dividing the coefficient of $y^{k-c}v^c$ by $\binom kc$ gives $c!X_{n-k,c}/k!$. For $k\geq2$, Lemma \ref{lem6} (iv) yields
\[
 \big((k-1)!X_{n-k,k-1}\big)^2
 \geq k!(k-2)!X_{n-k,k}X_{n-k,k-2}.
\]
Dividing both sides by $k!(k-2)!$ and applying Lemma \ref{lem3}, we obtain
\[
 X_{n-k,k}X_{n-k,k-2}\leq
 \frac{k-1}{k}X_{n-k,k-1}^2=\frac{k-1}{k}c_{n-1}^2.
\]
When $k=1$, we have $X_{n-k,k-2}=0$, so both sides of the preceding inequality are zero.

We now fix the order of the permanents at $k-1$.
By Lemma \ref{lem6} (ii), extracting the coefficient of $y^{n-k+1}$ in $\widetilde F_P$ and multiplying it by $(n-k+1)!$ yields another Lorentzian polynomial,
$\sum_{|W|=k-1}\operatorname{per} H(G)[W]z^W$.
Multiplying this polynomial by $T(x,\mathbf z)$, deleting all terms divisible by some $z_i^2$, and then setting all $z_i=t$, we obtain
\[
        \sum_{b=0}^{n-k+1} X_{b,k-1}\, x^{n-b}t^{b+k-1}.
\]
By Lemma \ref{lem6} (ii) and (iii), this is a binary Lorentzian polynomial of degree $n+k-1$.
Dividing each coefficient by the corresponding binomial coefficient gives a log-concave sequence by Lemma \ref{lem6} (iv). The term of this sequence corresponding to $x^{n-b}t^{b+k-1}$ is
\[
      \frac{X_{b,k-1}}{\binom{n+k-1}{n-b}}
       =\frac{(n-b)!(b+k-1)!}{(n+k-1)!}X_{b,k-1}.
\]
For $k\leq n-1$, take $b=n-k-1,n-k,n-k+1$. Using the identity
\[
 \frac{\binom{n+k-1}{k+1}\binom{n+k-1}{k-1}}
      {\binom{n+k-1}{k}^2}
   =\frac{n-1}{n}\frac{k}{k+1},
\]
together with Lemma \ref{lem3}, we obtain
\[
 X_{n-k+1,k-1}X_{n-k-1,k-1}
 \leq\frac{n-1}{n}\frac{k}{k+1}X_{n-k,k-1}^2
 =\frac{n-1}{n}\frac{k}{k+1}c_{n-1}^2.
\]
When $k=n$, we have $X_{n-k-1,k-1}=0$, so the inequality still holds. For fixed $\beta$, both $X_{b,c}$ and $c_{n-1}$ are polynomials in $q$. Letting $q$ approach $1$ and $-1$ from within $(-1,1)$, we see by continuity that both inequalities also hold for $|q|=1$. Both estimates remain valid for graphs with isolated vertices. Indeed, if $U\cup W=V$, then at least one of the matrices $H(G)[U]$ and $H(G)[W]$ has a zero row, and hence $X_{n-k,k}=X_{n-k+1,k-1}=0$.

We now apply these two estimates to the case $1\leq k<37n/60$.
Since $A_{n-k}=c_n>0$, Lemma \ref{lem13} implies that the ratios
\[
 U=\frac{A_{n-k}}{A_{n-k-1}+A_{n-k}},\qquad
 W=\frac{A_{n-k}}{A_{n-k}+A_{n-k+1}}
\]
satisfy $U+W\leq1+2/n$. Lemmas \ref{lem8} and \ref{lem10} give $A_h\geq0$ $(0\leq h\leq n-1)$, so $U,W>0$. Moreover, since $H(G)$ is positive semidefinite and $1\leq n-k\leq n-1$, applying Lemma \ref{lem14} with $B=H(G)$ and $h=n-k$ gives
\[
 \frac{A_{n-k-1}}{A_{n-k}}\geq
  \frac{\binom{n-1}{n-k-1}}{\binom{n-1}{n-k}}=\frac{n-k}{k},
 \qquad U\leq\frac{k}{n}.
\]
Let $\alpha=(k-1)/k$ and $\eta=(n-1)k/(n(k+1))$. By Lemma \ref{lem3},
\[
 U X_{n-k,k}=W X_{n-k+1,k-1}=A_{n-k}=c_n.
\]
Multiplying the bounds for $X_{n-k,k}X_{n-k,k-2}$ and $X_{n-k+1,k-1}X_{n-k-1,k-1}$ by $U$ and $W$, respectively, we obtain
\[
 c_n X_{n-k,k-2}\leq\alpha U c_{n-1}^2,\qquad
 c_n X_{n-k-1,k-1}\leq\eta W c_{n-1}^2.
\]
Adding these inequalities and using $c_{n-1}>0$ and $U+W\leq1+2/n$, we obtain
\begin{align*}
  \frac{c_n c_{n-2}}{c_{n-1}^2}
   &=\frac{A_{n-k}(X_{n-k,k-2}+X_{n-k-1,k-1})}{c_{n-1}^2}\\*
   &\leq \alpha U+\eta W=\eta(U+W)+(\alpha-\eta)U\\*
   &\leq \eta\left(1+\frac2n\right)+(\alpha-\eta)U .
\end{align*}
Since $0<U\leq k/n$, we have
\[
 (\alpha-\eta)U=\frac{(k^2-n)U}{nk(k+1)}
 \leq\frac{kU}{n(k+1)}\leq\frac{k^2}{n^2(k+1)}.
\]
Moreover, $k<37n/60$ implies $k^2+nk<n^2$. Therefore,
\[
 \frac{c_n c_{n-2}}{c_{n-1}^2}
 \leq\eta\left(1+\frac2n\right)+\frac{k^2}{n^2(k+1)}
 =1-\frac{n^2-(n-2)k-k^2}{n^2(k+1)}<1.
\]
It follows that $c_{n-2}c_n<c_{n-1}^2$.

Combining the two cases with the argument for $c_n=0$, we obtain $c_{n-1}^2\geq c_{n-2}c_n$, with strict inequality whenever $c_{n-1}>0$. Thus, for every $1\leq r\leq n-1$, we have $c_r^2\geq c_{r-1}c_{r+1}$. Let $b=\max\{r:c_r>0\}$. Since $c_0>0$ and the coefficient sequence has no internal zeros, all the terms $c_0,c_1,\ldots,c_b$ are positive. If $1\leq r\leq b-1$ and $r\leq n-2$, then $rc_r^2\geq(r+1)c_{r-1}c_{r+1}$ gives
\[
 c_r^2\geq\frac{r+1}{r}c_{r-1}c_{r+1}>c_{r-1}c_{r+1}.
\]
When $b=n$, we also have $c_{n-1}^2>c_{n-2}c_n$. Thus the sequence of positive terms is strictly log-concave.
If $b\geq2$, then
\[
 \frac{c_1}{c_0}>\frac{c_2}{c_1}>\cdots>\frac{c_b}{c_{b-1}}.
\]
Among the indices $1\leq r\leq b$, let $m$ be the largest index $r$ for which $c_r\geq c_{r-1}$. If no such index exists, let $m=0$. The monotonicity of the ratios above gives $c_0\leq\cdots\leq c_m\geq\cdots\geq c_b$. If $b\leq1$, there are at most two positive terms, and they also form a unimodal sequence. Since all terms with indices greater than $b$ are zero, the entire sequence is unimodal. This completes the proof of Theorem \ref{thm1}.\qed

\clearpage
\section{Summary}\label{sec6}

In this paper, we prove that when $\beta>0$ and $|\gamma|\leq\beta$, the sequence of absolute values of the coefficients of each hook immanantal polynomial of the linear combination matrix $H(G)$ is unimodal and log-concave. When $\beta>0$ and $|\gamma|\leq\beta$, the linear combination matrix $H(G)=\beta D(G)+\gamma A(G)$ is positive semidefinite for every graph $G$.
However, when $H(G)$ is not positive semidefinite, the sequence of absolute values of the coefficients of its hook immanantal polynomial may be neither unimodal nor log-concave. For example, let $G=K_{1,5}$, $\beta=1/5$, and $\gamma=1$. The second-order principal minor corresponding to the center and any leaf is $-4/5$, so $H(G)$ is not positive semidefinite. Take $\lambda=(2,1^4)$. In the expansion of $\operatorname{Imm}_\lambda(xI_6-H(G))$, only the identity permutation and the transpositions corresponding to the five edges have nonzero contributions. By Lemma \ref{lem1} (ii), $\chi_\lambda(\mathrm{id})=5$, and for any transposition $\tau$, $\chi_\lambda(\tau)=-3$. Therefore,
\[
 \operatorname{Imm}_\lambda(xI_6-H(G))=5\left(x-\frac15\right)^4
 \left[\left(x-1\right)\left(x-\frac15\right)-3\right].
\]
The corresponding sequence of absolute values of the coefficients is
\[
 \left(5,10,8,\frac{48}{5},\frac{79}{25},\frac{274}{625},\frac{14}{625}\right).
\]
From $10>8<48/5$ and $8^2<10\cdot(48/5)$, we see that this sequence is neither unimodal nor log-concave.

For $\beta>0$ and $|\gamma|\leq\beta$, it is worth investigating whether the sequence of absolute values of the coefficients of the immanantal polynomial of $H(G)$ is still unimodal or log-concave for every non-hook partition.

\noindent{\bf Data Availability}\\
{No data were used to support this study.}

\end{document}